\documentclass[12pt,oneside]{amsart}

\usepackage{tikz}
\usepackage{tkz-euclide}

\usepackage[T1]{fontenc}
\usepackage[utf8]{inputenc}
\usepackage{lmodern}
\usepackage{microtype}
\usepackage[a4paper,margin=31mm]{geometry}
\usepackage{amsmath,amssymb,amsthm,mathtools}
\usepackage{booktabs,tabularx,array}
\usepackage{enumitem}
\usepackage{xcolor}
\usepackage[colorlinks=true,linkcolor=blue,citecolor=blue,urlcolor=blue]{hyperref}
\usepackage{todonotes}

\definecolor{linkblue}{RGB}{20,65,120}
\hypersetup{
  colorlinks=true,
  linkcolor=linkblue,
  citecolor=linkblue,
  urlcolor=linkblue,
  pdfauthor={Alexei Miasnikov and Alexander Ushakov},
  pdftitle={Subgroup Membership in Metabelian Groups
and Relative Module Membership}  
}

\setlist[itemize]{leftmargin=2em,itemsep=2pt,topsep=4pt}
\setlist[enumerate]{leftmargin=2.2em,itemsep=3pt,topsep=4pt}

\newtheorem{theorem}{Theorem}[section]
\newtheorem{proposition}[theorem]{Proposition}
\newtheorem{lemma}[theorem]{Lemma}
\newtheorem{corollary}[theorem]{Corollary}
\theoremstyle{definition}

\theoremstyle{remark}
\newtheorem{remark}[theorem]{Remark}

\newcommand{\TC}{\mathsf{TC}^{0}}
\newcommand{\AC}{\mathsf{AC}^{0}}
\newcommand{\ACC}{\mathsf{ACC}^0}

\newcommand{\Z}{\mathbb Z}
\newcommand{\F}{\mathbb F}

\newcommand{\WP}{\operatorname{WP}}
\newcommand{\GWP}{\operatorname{GWP}}

\newcommand{\id}{\operatorname{id}}

\newcommand{\adj}{\operatorname{adj}}

\newcommand{\ev}{\operatorname{ev}}

\DeclareMathOperator{\GL}{GL}

\usepackage{xspace}
\newcommand{\DLOGTIME}{\ensuremath{\mathsf{DLOGTIME}}\xspace}

\newcommand{\Q}{\mathbb Q}
\newcommand{\ann}{\operatorname{Ann}}
\newcommand{\Frac}{\operatorname{Frac}}
\newcommand{\Mat}{\operatorname{Mat}}
\newcommand{\Tor}{\operatorname{Tor}}

\newcommand{\NN}{\mathbb N}
\newcommand{\wU}{\widetilde U}

\newcommand{\gp}[1]{{\left\langle #1 \right\rangle}}

\newcommand{\Set}[2]{\left\{\, #1 \;\middle|\; #2 \,\right\}}

\usepackage{xparse}
\NewDocumentCommand{\ncl}{m g}{%
  \langle\!\langle #1%
  \IfValueT{#2}{\;|\;#2}%
  \rangle\!\rangle
}

\title[Subgroup Membership in Metabelian Groups]
{Subgroup Membership in Metabelian Groups
and Relative Module Membership}
\author{Alexei Miasnikov}
\email{amiasnik@stevens.edu}

\author{Alexander Ushakov}
\email{aushakov@stevens.edu}

\address{Department of Mathematical Sciences,
Stevens Institute of Technology,
Hoboken, NJ 07030, USA}

\begin{document}

\begin{abstract}
We prove that the subgroup membership problem
for every fixed finitely generated subgroup $H$
of a fixed finitely generated metabelian group $G$
belongs to \DLOGTIME-uniform $\TC$.
The input is an ordinary word over a fixed
generating set of $G$.
No finite presentation of $G$ is required.
The proof relies on a general relative module
membership theorem.
Let $S$ be an affine $\Z$-algebra, let $R$ be
an affine $S$-algebra, and let $A$ be a finitely
generated $R$-module.
For fixed algebraic data, we establish a
\DLOGTIME-uniform $\TC$ algorithm for membership
in a finitely generated $S$-submodule of $A$,
given polynomial expressions with binary integer
coefficients and polynomially bounded exponents.
A key ingredient is uniform testing of divisibility
by variable powers of a fixed prime in fixed modules.

As applications to commutative algebra, we obtain
constant-depth algorithms for subalgebra membership,
membership in products of variable ideal powers,
testing integral dependence, membership in integral
closures of ideal powers, and solvability of
restricted linear systems.
We also establish a Magnus intersection theorem
that yields an explicit construction of split
metabelian embeddings.
\end{abstract}



\maketitle

\section{Introduction}
\label{sec:introduction}

The subgroup membership problem asks whether a given
element of a group belongs to a specified subgroup.
Its computational complexity depends on which data
are allowed to vary.
In this paper, both the ambient group and the subgroup
are fixed, and the input is an ordinary, uncompressed
word over a finite generating set of the ambient group.
Our main result is the following.

\begin{theorem}\label{thm:main}
Let $G$ be a fixed finitely generated metabelian group
with a finite generating set $X$, and let $H\leq G$
be a fixed finitely generated subgroup. Then
\[
\GWP(G,H):=
\{w\in(X^{\pm1})^*:\overline w\in H\}
\in\text{\DLOGTIME-uniform }\TC.
\]
\end{theorem}

The group $G$ need not be finitely presented.
All auxiliary algebraic constructions may depend
on the fixed pair $(G,H)$.
The complexity bound is independent of the choice
of finite generating set, since changes of generators
are implemented by fixed letter substitutions
with identity padding.

\subsection{Earlier work and the main difficulty}

The module-theoretic approach to algorithmic problems
in metabelian groups is classical.
For a finitely generated metabelian group $G$,
the derived subgroup $G'$ is a finitely generated
module over the Noetherian ring $\Z[G/G']$.
This framework was developed systematically by
Baumslag, Cannonito, and Robinson \cite{BCR1994}.
Romanovskii established decidability of subgroup
membership in finitely generated metabelian groups
\cite{Romanovskii1980}.
Related algorithms for free metabelian groups
appear in \cite{BMO2010}.

For finitely generated nilpotent groups,
Myasnikov and Wei{\ss}~\cite{MW2022}
established \DLOGTIME-uniform $\TC$ algorithms
for subgroup membership.
Their results are uniform over groups of bounded
rank and nilpotency class, with the group presentation
and subgroup generators supplied as part of the input
under suitable encoding conventions.
Our result applies to arbitrary finitely generated
metabelian groups, but requires both the ambient
group and the subgroup to be fixed.

For the special case $H=\{1\}$, corresponding
to the ordinary word problem, the complexity
bound of Theorem~\ref{thm:main} is already known.
Combining Wehrfritz's quasi-linearity theorem
\cite{Wehrfritz1975} with complexity results for
solvable linear groups \cite{KL2018,BFLW2020}
places the word problem of every fixed finitely
generated metabelian group in
\DLOGTIME-uniform $\TC$.
We recall this result in Section~\ref{sec:wordproblem}
and use it to establish uniform zero testing
in fixed modules over affine $\Z$-algebras.

The principal difficulty in extending this result
to subgroup membership is the presence of two
different coefficient rings.
Writing $Q=G/G'$ and letting $L\leq Q$ be the image
of $H$, the intersection $H\cap G'$ is naturally
a $\Z[L]$-submodule of the $\Z[Q]$-module $G'$.
It need not, however, be a $\Z[Q]$-submodule.
Consequently, subgroup membership cannot in general
be reduced directly to zero testing in a finitely
generated $\Z[Q]$-module.
Instead, one must test membership in a submodule
defined over a smaller coefficient ring.
We refer to this as the \emph{relative module
membership problem}.
The distinction is essential: a module finitely
generated over the larger ring need not be finitely
generated over the smaller one.
The main algebraic task is therefore to recover
coordinates in suitable finitely generated modules
over the smaller ring while retaining enough integral
information to decide membership.

\subsection{Reduction to relative module membership}

As a structural result of independent interest,
we establish a Magnus intersection theorem and
deduce an alternative proof of the split embedding
theorem for finitely generated metabelian groups
(cf.~\cite[Theorem~3.4]{Jacoboni2019}).
The resulting embedding also induces a
DLOGTIME-uniform $\AC$ substitution on words
(Corollary~\ref{cor:split}).

For the proof of Theorem~\ref{thm:main}, however,
we work directly with a free metabelian cover,
thereby retaining a torsion-free abelian quotient.
Using the Magnus embedding and its interpretation
in terms of flows, Proposition~\ref{prop:generalreduction}
reduces subgroup membership to testing
\[
f\in N+\sum_j\Z[L]k_j
\subseteq\Z[\Z^r]^r,
\]
where $N$ is a fixed $\Z[\Z^r]$-submodule of $\Z[\Z^r]^r$,
$L\leq\Z^r$ is fixed, and the $k_j$ are fixed vectors.
A word of length $n$ gives rise to $O(n)$ signed
monomials with exponent magnitudes $O(n)$.
Passing to the quotient by $N$, we obtain a
relative membership problem for a finitely generated
module over an affine extension of a Laurent
polynomial ring.

The following theorem provides the required
complexity bound.
Throughout, all algebras are commutative and unital,
and affine means finitely generated as an algebra.

\begin{theorem}[Integral relative membership]
\label{thm:relative}
Let $S$ be an affine $\Z$-algebra,
let $R$ be an affine $S$-algebra,
let $A$ be a finitely generated $R$-module,
and let $K\leq A$ be a finitely generated
$S$-submodule.
For fixed algebraic data, membership in $K$
is decidable in \DLOGTIME-uniform $\TC$,
given an element of $A$ represented by a list of
monomials in fixed $\Z$-algebra generators of $R$
and fixed $R$-module generators of $A$, with binary
integer coefficients and polynomially bounded
exponents.
\end{theorem}

\subsection{Applications to commutative algebra}
\label{subsec:commutative-applications}

Theorem~\ref{thm:relative} has several applications
independent of group theory.
These include membership in fixed affine subalgebras,
membership in variable powers of fixed ideals and
their integral closures, testing integral dependence,
and solvability of linear systems with unknowns
restricted to a smaller coefficient ring.

\begin{corollary}[Subalgebra membership]
\label{cor:subalgebra}
Let $k$ be $\Z$, $\Q$, or a fixed finite field.
Let $R$ be a fixed affine $k$-algebra and let
$S\subseteq R$ be a fixed affine $k$-subalgebra.
Then membership in $S$ is decidable in
\DLOGTIME-uniform $\TC$, given an element of $R$
represented by a list of monomials in fixed
$k$-algebra generators of $R$, with polynomially
bounded exponents.
Integer and rational coefficients are encoded
in binary, while finite-field coefficients
are given in a fixed encoding.
\end{corollary}

For fixed polynomial subalgebras over well-endowed
fields, Kayser obtained a $\mathsf{PSPACE}$ upper
bound, allowing unrestricted binary-encoded
exponents \cite[Theorem~3.2]{Kayser2025}.
Kayser also established a $\TC$ upper bound
for monomial subalgebra membership with a fixed
number of variables and unary-encoded exponents,
allowing the generating monomials to vary
\cite[Theorem~5.2]{Kayser2025}.
For $\Q$ and fixed finite fields, our result
provides a \DLOGTIME-uniform $\TC$ algorithm
for arbitrary fixed polynomial subalgebras,
under the assumption of polynomially bounded
exponents.
It also applies to fixed affine algebras that
are not necessarily polynomial rings.

Throughout the following corollaries, $k$ is $\Z$,
$\Q$, or a fixed finite field, and input elements
are represented by polynomial expressions as in
Corollary~\ref{cor:subalgebra}, using fixed module
generators when appropriate.

The next result generalizes prime-power divisibility
to membership in products of variable powers of
arbitrary fixed ideals.
The connection with relative module membership
is provided by multi-Rees algebras and their
associated modules.

\begin{corollary}[Membership in variable ideal powers]
\label{cor:ideal-powers}
Let $R$ be a fixed affine $k$-algebra, let
$I_1,\ldots,I_s$ be fixed ideals of $R$, and let
$M$ be a fixed finitely generated $R$-module.
Given an element $g\in M$ and nonnegative unary
integers $n_1,\ldots,n_s$, one can decide whether
\[
g\in I_1^{n_1}\cdots I_s^{n_s}M
\]
in \DLOGTIME-uniform $\TC$.
\end{corollary}

In particular, Corollary~\ref{cor:ideal-powers}
gives uniform constant-depth algorithms for
divisibility by variable powers of fixed ring
elements, congruence testing modulo variable
powers of fixed ideals, and computation of
truncated ideal-adic orders.
The ideals need not be principal, and the ambient
algebra may have zero divisors.

A further application concerns integral dependence
over a fixed affine subalgebra.
Here the degree of a possible integral dependence
equation is not specified as part of the input.

\begin{corollary}[Integral dependence]
\label{cor:integral-dependence}
Let $R$ be a fixed affine $k$-algebra and let
$S\subseteq R$ be a fixed affine $k$-subalgebra.
Given an element $f\in R$, one can decide whether
$f$ is integral over $S$ in
\DLOGTIME-uniform $\TC$.
\end{corollary}

Combining integral dependence with the Rees
algebra construction yields a corresponding
complexity bound for membership in integral
closures of variable ideal powers.

\begin{corollary}[Integral closures of ideal powers]
\label{cor:integral-closures}
Let $R$ be a fixed affine $k$-algebra and let
$I$ be a fixed ideal of $R$.
Given an element $g\in R$ and a nonnegative
unary integer $n$, one can decide whether
\[
g\in\overline{I^n}
\]
in \DLOGTIME-uniform $\TC$, where
$\overline{I^n}$ denotes the integral closure
of the ideal $I^n$ in $R$.
\end{corollary}

Finally, relative module membership admits
a natural interpretation as the solvability
of linear systems over an ambient ring with
unknowns restricted to a smaller coefficient ring.

\begin{corollary}[Restricted linear systems]
\label{cor:restricted-linear}
Let $R$ be a fixed affine $k$-algebra, let
$S\subseteq R$ be a fixed affine $k$-subalgebra,
and let $H\in\Mat_{m\times q}(R)$ be a fixed matrix.
Given a vector $b\in R^m$, one can decide whether
the system
\[
Hx=b
\]
admits a solution $x\in S^q$ in
\DLOGTIME-uniform $\TC$.
\end{corollary}

For polynomial algebras, this includes deciding
whether an input polynomial $f(x)$ admits
a decomposition of the form
\[
f(x)=\sum_{j=1}^q
h_j(x)P_j(g_1(x),\ldots,g_s(x)),
\]
where the polynomials $h_j,g_i$ are fixed
and the $P_j$ are unknown polynomials over $k$.

These applications illustrate the role of
relative module membership as a general
constant-depth computational framework for
problems involving fixed affine algebras
and distinct coefficient rings.

\subsection{Strategy of the proof}

The proof of Theorem~\ref{thm:relative} separates
coordinate extraction from the final membership test.
The first objective is to replace the potentially
infinitely generated $S$-module $A$ by suitable
finitely generated $S$-modules containing the image
of $K$.
This cannot generally be achieved by a single
localization, since localization may destroy
information relevant to integral membership.

Instead, we use the rationalization of $A$
and a suitable bounded-torsion quotient.
In characteristic zero, coordinates are recovered
up to powers of a fixed integer.
In bounded torsion, coordinates are recovered
directly over the smaller coefficient ring.
The remaining integral obstruction is then
expressed as divisibility by a variable power
of a fixed integer.

More precisely, the proof consists of four stages.

\begin{enumerate}
\item
\textit{Uniform arithmetic and zero testing.}
Section~\ref{sec:arithmetic} develops the required
polynomial arithmetic, including powers of fixed
matrices and polynomiality testing.
It also establishes uniform zero testing in fixed
modules by reduction to the metabelian word problem.

\item
\textit{Coordinate extraction.}
Section~\ref{sec:envelopes} uses primary decomposition,
Noether normalization, and finite evaluation maps
to recover coordinates near the fixed submodule $K$.
These procedures either certify nonmembership or
produce expressions in fixed finitely generated
$S$-modules, with controlled denominators in
characteristic zero.

\item
\textit{Variable prime-power divisibility.}
Section~\ref{sec:divisibility} establishes a uniform
$\TC$ algorithm for testing whether an element of
a fixed module is divisible by $p^r$, where $p$
is fixed and $r$ is given in unary.
The proof constructs a fixed larger module in
which a candidate root can be computed and then
tests whether this root belongs to the original
module.

\item
\textit{Integral membership.}
Section~\ref{sec:assembly} combines the coordinate
extraction procedures with saturation and the
adjunction of fixed roots.
The original membership problem is thereby reduced
to zero testing and variable prime-power divisibility
in fixed finitely generated modules.
\end{enumerate}

A crucial feature of the construction is that all
primary decompositions, normalization parameters,
evaluation maps, and auxiliary matrices depend
only on the fixed algebraic data.
The input-dependent computations consist of a
fixed number of uniform $\TC$ transductions.
In particular, neither factorization of
input-dependent integers nor Smith normal form
computations of growing dimension are required.

Section~\ref{sec:commutative-applications}
establishes the applications of the relative
membership theorem to commutative algebra.

Finally, Section~\ref{sec:free} gives a more direct
argument for free metabelian groups, illustrating
why the general relative membership theorem is
needed when passing to arbitrary metabelian
quotients.

\section{Circuit complexity}
\label{se:circuit-complexity}

We recall the basic notions of circuit complexity
and uniformity; see~\cite{Vollmer1999} for details.
A Boolean circuit is a finite directed acyclic graph
whose vertices are input, constant, or Boolean function
gates. Its size is the number of gates, its depth is
the length of a longest directed path, and the fan-in
of a gate is the number of its inputs.
A circuit family $(C_n)_{n\geq1}$ recognizes a language
if $C_n$ computes its characteristic function on
inputs of length $n$.

We consider three classes of languages recognized by
polynomial-size, constant-depth circuit families:
\begin{itemize}
\item
$\AC$: circuits with unbounded-fan-in AND and OR
gates and NOT gates.

\item
$\ACC$: $\AC$ circuits augmented by modular counting
gates $\mathrm{MOD}_m$, for fixed integers $m\geq2$,
which test whether the number of inputs equal to $1$
is divisible by $m$.

\item
$\TC$: $\AC$ circuits augmented by majority gates,
which test whether at least half of their inputs
are equal to $1$.
\end{itemize}
In the nonuniform setting, these classes satisfy
\[
\AC\subsetneq\ACC\subseteq\TC,
\]
where the strictness of the second inclusion is open.
We also use multi-output circuits to compute
functions with polynomially bounded output length,
referring to such computations as transductions.

\subsection{Uniformity}

A circuit family is \emph{\DLOGTIME-uniform}
if its direct-connection language is decidable
in deterministic logarithmic time on a random-access
machine.
Unless stated otherwise, all circuit classes,
transductions, and reductions in this paper
are \DLOGTIME-uniform.

\subsection{Reductions}

An $\AC$ many-one reduction from a language $A$
to a language $B$, denoted by $A\leq_m^{\AC}B$,
is an $\AC$-computable function $f$ satisfying
\[
w\in A\quad\Longleftrightarrow\quad f(w)\in B.
\]
An $\AC$-Turing reduction, denoted by
$A\leq_T^{\AC}B$, is a uniform polynomial-size,
constant-depth circuit computation with oracle
gates for membership in $B$.

Uniform $\AC$ and $\TC$ transductions are closed
under composition when intermediate outputs
are padded to fixed polynomially bounded lengths.
In particular, a computation consisting of a fixed
number of uniform $\TC$ stages is again a uniform
$\TC$ computation.
This remains true when each stage performs
polynomially many independent computations
in parallel.
We use this principle throughout the paper.

\subsection{Arithmetic in $\TC$}

Iterated integer addition, iterated integer
multiplication, and integer division are computable
in \DLOGTIME-uniform $\TC$~\cite{HAB2002}.
We use these results for arithmetic on polynomially
many integers of polynomial bit length.
In particular, powers of integers with polynomially
bounded nonnegative exponents, factorials of
polynomially bounded integers, and the corresponding
binomial and multinomial coefficients are computable
in uniform $\TC$.

\section{Encodings and uniformity conventions}
\label{sec:encoding}

Unless explicitly specified as part of the input,
all rings, modules, maps, generating lists, and
algebraic decompositions are fixed.
In particular, the numbers of variables, generators,
and primary components are constants.

Input polynomials are represented by lists of
coefficient--exponent pairs, allowing repeated
monomials.
For inputs of length $n$, coefficient bit lengths
and exponent magnitudes are bounded by $n^c$
for some fixed constant $c$.
Polynomial expressions in fixed algebra generators
use nonnegative exponents. When Laurent generators
are needed, their inverses are included among the
fixed algebra generators.
Rational coefficients are represented by binary
numerators and positive denominators, not necessarily
in lowest terms.
Since the number of variables is fixed, the number
of possible exponent tuples is polynomial in $n$.
Summing the coefficients associated with each tuple
converts a polynomial to a dense coefficient array
in uniform $\TC$.

All computations use exact finite arrays, with
polynomially bounded degrees and coefficient
bit lengths.
Numerical parameters used as exponents or summation
bounds are polynomially bounded in the original
input length.
Arrays are padded to power-of-two side lengths,
with indices represented by tuples of fixed
dimension.
Fixed repetitions and coordinate selections
therefore admit \DLOGTIME-uniform wiring.
Numerical comparisons, index arithmetic, and
coefficient sums are performed by uniform
arithmetic subcircuits.
Word transductions use identity padding.
All intermediate outputs are padded to fixed
polynomial-size bounds depending only on the
original input length.

All enumerations use polynomial-size index sets
of fixed dimension, and all products of matrix
powers involve only a fixed number of factors.
Input-dependent parameters affect array sizes
and contents, but not the number of sequential
computational stages.

We use the conventions $g^h=h^{-1}gh$ and
$[g,h]=g^{-1}h^{-1}gh$.
Abelian normal subgroups are written additively
when regarded as modules.
If $A\unlhd G$ is abelian, right conjugation defines
the right $\Z[G/A]$-action
\[
a\cdot(gA)=a^g.
\]
For the Magnus embedding and commutative-algebra
arguments, we use the associated left action
\[
(gA)\cdot a=a^{g^{-1}}.
\]
The two actions are related by the canonical
group-ring anti-involution induced by
$q\mapsto q^{-1}$ and yield the same invariant
submodules.
When $G/A$ is abelian, this anti-involution
is a ring automorphism.

\section{The word problem in finitely generated metabelian groups}
\label{sec:wordproblem}

Following~\cite{KL2018,BFLW2020}, a finite generating
set $\Sigma$ of a group $G$ is called \emph{standard}
if it is closed under inverses and contains the identity.
This allows words to be padded without changing
the elements they represent.
For $u,v\in\Sigma^*$, write $u=_G v$ if $u$ and $v$
represent the same element of $G$.
The \emph{word problem} of $G$ is the language
\[
\WP(G,\Sigma)=\Set{w\in\Sigma^*}{w=_G1}.
\]
We write $\WP(G)$ when the generating set is understood.

\begin{theorem}\label{thm:wordproblem}
Let $G$ be a fixed finitely generated metabelian group.
Then:
\begin{enumerate}
\item
$\WP(G)$ belongs to \DLOGTIME-uniform $\TC$.
\item
If $G$ is finite, then $\WP(G)$ belongs to
\DLOGTIME-uniform $\ACC$.
\item
If $G$ is infinite, then $\WP(G)$ is complete for
\DLOGTIME-uniform $\TC$ under uniform $\AC$-Turing
reductions.
\end{enumerate}
\end{theorem}

\begin{proof}
By Wehrfritz's quasi-linearity theorem
\cite[Corollary~1.2]{Wehrfritz1975},
there is an embedding
\[
G\hookrightarrow\prod_{i=1}^k\GL_{d_i}(F_i),
\]
where each $F_i$ is a field.
The projection images $G_i$ are finitely generated
solvable linear groups, whose word problems belong
to uniform $\TC$ by
\cite[Theorem~17]{BFLW2020}.
Since the embedding is injective, fixed letter
substitutions reduce $\WP(G)$ to the conjunction
of the word problems in the groups $G_i$.
This proves~(1).

If $G$ is finite, assertion~(2) follows directly
from \cite[Theorem~17]{BFLW2020}.
Suppose that $G$ is infinite.
If $G/G'$ is infinite, an element of infinite order
in $G/G'$ lifts to an element of infinite order in $G$.
Otherwise, $G'$ is an infinite finitely generated
abelian group, being of finite index in $G$.
Thus $G$ contains an infinite cyclic subgroup.

The embedding $\Z\hookrightarrow G$ induces a
uniform reduction
\[
\WP(\Z)\leq_m^{\AC}\WP(G)
\]
by fixed letter substitution with identity padding.
Since $\WP(\Z)$ is $\TC$-complete under uniform
$\AC$-Turing reductions
\cite[Theorem~17]{BFLW2020},
assertion~(3) follows.
\end{proof}

\begin{remark}[Sharpness of the complexity bound]
For every infinite finitely generated metabelian
group $G$, Theorem~\ref{thm:wordproblem}(3) implies
that the special case $H=\{1\}$ of
Theorem~\ref{thm:main} is $\TC$-complete under
uniform $\AC$-Turing reductions.
Thus the general complexity bound is sharp
with respect to these reductions.
\end{remark}

We use Theorem~\ref{thm:wordproblem}(1) in
Section~\ref{se:zero} to establish uniform zero
testing in fixed modules over affine $\Z$-algebras.

\section{A structural embedding into split metabelian groups}
\label{sec:structural}

We first establish a structural result concerning
Magnus embeddings and quotients.
The objective is to embed an arbitrary finitely
generated metabelian group into a split metabelian
group whose top group is the abelianization of
the original group.
The key step is to control the intersection of
the Magnus image with a normal subgroup of the
ambient wreath product.
For the classical Magnus embedding and its
interpretation in terms of flows on Cayley graphs,
see~\cite{Magnus1939,GSU2015}.

\subsection{Magnus embedding}
\label{se:Magnus-embedding}

Let $F=F(X)$ be a free group with finite basis
$X=\{x_1,\ldots,x_r\}$, and let $V\unlhd F$.
Put
\[
D_0=F/V',
\qquad
B_0=F/V,
\]
and let $C_0$ be the free abelian group with basis $X$.
The Magnus embedding is
\[
\mu_V:D_0\hookrightarrow
W_0=C_0\wr B_0=\overline C_0\rtimes B_0,
\qquad
\overline C_0=C_0^{(B_0)}.
\]
Elements of $W_0$ are pairs $(f,b)$, where
$f:B_0\to C_0$ has finite support, with multiplication
\[
(f,b)(g,c)=(f+b\cdot g,bc),
\qquad
(b\cdot g)(x)=g(b^{-1}x).
\]
We identify $\overline C_0$ and $B_0$ with their
natural subgroups of $W_0$.
For $x\in B_0$ and $c\in C_0$, let $\delta_x^c$
denote the function supported at $x$ with value $c$.

\subsection{The quotient diagram}
\label{se:wreath-quotient}

Let $U\unlhd F$ and put
\[
B_1=UV/V,\qquad
D_1=F/(UV)',\qquad
W_1=C_0\wr(B_0/B_1).
\]
Identifying $B_0/B_1$ with $F/UV$, consider the diagram
\begin{equation}\label{eq:diagram}
\begin{tikzpicture}[>=stealth,baseline=(current bounding box.center)]
\node (D0) at (0,0) {$D_0$};
\node (D1) at (0,-1.5) {$D_1$};
\node (W0) at (4,0) {$W_0$};
\node (W1) at (4,-1.5) {$W_1$};

\draw[right hook->] (D0) -- (W0)
    node[midway,above] {$\mu_V$};
\draw[right hook->] (D1) -- (W1)
    node[midway,above] {$\mu_{UV}$};
\draw[->>] (D0) -- (D1)
    node[midway,left] {$\rho$};
\draw[->>] (W0) -- (W1)
    node[midway,right] {$q$};
\end{tikzpicture}
\end{equation}
where $\rho$ is the natural projection and
\[
q(f,b)=(\overline f,bB_1),
\qquad
\overline f(xB_1)=\sum_{y\in xB_1}f(y).
\]

\begin{lemma}\label{lem:cosetsum}
The map $q$ is a surjective homomorphism with
\[
\ker q=B_1[B_1,\overline C_0]
=\ncl{B_1}_{W_0}.
\]
\end{lemma}

\begin{proof}
The identity
\[
\overline{b\cdot f}=(bB_1)\cdot\overline f
\]
shows that $q$ is a homomorphism.
Surjectivity follows by lifting finitely supported
functions to functions supported on coset representatives.

The kernel of $q|_{\overline C_0}$ consists of functions
whose sum on each coset of $B_1$ is zero.
Since $B_1\unlhd B_0$, these are precisely the sums
of differences
\[
\delta_{bx}^c-\delta_x^c
=b\cdot\delta_x^c-\delta_x^c,
\qquad b\in B_1.
\]
Hence
$\ker(q|_{\overline C_0})=[B_1,\overline C_0]$,
and therefore
$\ker q=B_1[B_1,\overline C_0]
=\ncl{B_1}_{W_0}$.
\end{proof}

\begin{lemma}\label{lem:diagram}
Diagram~\eqref{eq:diagram} commutes.
\end{lemma}

\begin{proof}
For every $x_i\in X$,
\[
q\mu_V(x_iV')
=q(\delta_{1_{B_0}}^{x_i},x_iV)
=(\delta_{1_{B_0/B_1}}^{x_i},x_iUV)
=\mu_{UV}\rho(x_iV').
\]
Thus $q\mu_V=\mu_{UV}\rho$.
\end{proof}

\subsection{An intersection property}
\label{se:intersection}

Let
\[
U=\ncl{r_i}{i\in I}_F,
\qquad
\wU=UV'/V'\unlhd D_0,
\]
where $I$ need not be finite.
Identifying $r_i$ with its image in $D_0$, write
\[
\mu_V(r_i)=(f_i,b_i),
\qquad b_i\in B_1,
\]
and define
\begin{align*}
P&=\ncl{(0,b_i),(f_i,1)}{i\in I}_{W_0},\\
P_1&=\ncl{(f_i,1)}{i\in I}_{W_0}.
\end{align*}
The subgroup $P$ is obtained by killing the base
and top coordinates of the relators separately.
A priori, this may impose additional relations
on the embedded group $D_0$.
The following lemmas show that no additional
relations arise in the intersection with
$\mu_V(D_0)$.

\begin{lemma}\label{lem:Pdecomp}
$P=(\ker q)P_1$.
\end{lemma}

\begin{proof}
Since the $b_i$ normally generate $B_1$ in $B_0$,
Lemma~\ref{lem:cosetsum} gives
$P=\ncl{B_1}_{W_0}P_1=(\ker q)P_1$.
\end{proof}

\begin{lemma}\label{le:qP}
$q(P)=q\mu_V(\wU)$.
\end{lemma}

\begin{proof}
By Lemma~\ref{lem:Pdecomp}, the subgroup $q(P)$
is normally generated in $W_1$ by the base elements
\[
q(f_i,1)=q\mu_V(r_i).
\]
Since the base group is abelian, conjugation of
its elements depends only on the top coordinate.
Moreover, $\mu_{UV}(D_1)$ projects onto the entire
top group $F/UV$.

Thus the normal closure of these elements in $W_1$
coincides with their normal closure in
$\mu_{UV}(D_1)=q\mu_V(D_0)$, namely $q\mu_V(\wU)$.
\end{proof}

\begin{proposition}[Intersection property]
\label{prop:intersection}
We have
\[
\mu_V(\wU)=\mu_V(D_0)\cap P.
\]
\end{proposition}

\begin{proof}
By Lemma~\ref{lem:diagram} and injectivity of
$\mu_{UV}$,
\begin{equation}\label{eq:kernel-inclusion}
\ker(q\mu_V)=\ker\rho
=(UV)'/V'\leq\wU,
\end{equation}
since $(UV)'\leq UV'$.
Each $\mu_V(r_i)=(f_i,1)(0,b_i)$ belongs to $P$,
so normality of $P$ gives
\[
\mu_V(\wU)\leq\mu_V(D_0)\cap P.
\]
Conversely, if $x\in\mu_V(D_0)\cap P$, then
Lemma~\ref{le:qP} gives $u\in\wU$ such that
$q(x)=q\mu_V(u)$.
By \eqref{eq:kernel-inclusion},
\[
x\mu_V(u)^{-1}
\in\mu_V(\ker(q\mu_V))
\leq\mu_V(\wU).
\]
Hence $x\in\mu_V(\wU)$.
\end{proof}

\subsection{Embedding into split metabelian groups}
\label{se:split-embedding}

The following corollary recovers a special case
of Jacoboni's embedding theorem
\cite[Theorem~3.4]{Jacoboni2019},
which additionally preserves associated prime
ideals and Krull dimension.

\begin{corollary}\label{cor:split}
Every finitely generated metabelian group $G$
embeds into a finitely generated split metabelian group
\[
E=M\rtimes Q,
\]
where $Q=G/G'$ and $M$ is a finitely generated
$\Z[Q]$-module.
For fixed $G$, the embedding induces a linear-length
\DLOGTIME-uniform $\AC$ substitution on words.
\end{corollary}

\begin{proof}
Write $G=F/U$, where $F$ is free of finite rank $r$.
Since $G$ is metabelian, $F''\leq U$.
Apply the preceding construction with $V=F'$.
Then
\[
D_0=F/F'',\qquad
\wU=U/F'',\qquad
B_0/B_1\cong F/UF'=Q.
\]
By Proposition~\ref{prop:intersection}, the composition
\[
D_0\xrightarrow{\mu_V}W_0\longrightarrow W_0/P
\]
has kernel $\wU$ and hence induces an embedding
\[
G\cong D_0/\wU\hookrightarrow W_0/P.
\]
By Lemma~\ref{lem:Pdecomp},
\[
W_0/P\cong W_1/q(P_1)
\cong (C_0\wr Q)/q(P_1).
\]
Since $q(P_1)$ is a normal subgroup contained
in the base group $\Z[Q]^r$, it is a
$\Z[Q]$-submodule. Thus
\[
W_0/P\cong M\rtimes Q,
\qquad
M=\Z[Q]^r/q(P_1).
\]
The module $M$ is generated by at most $r$ elements
over $\Z[Q]$, so $M\rtimes Q$ is finitely generated.
Replacing each input letter by a fixed word
representing its image, padded to a common
power-of-two block length, gives the required
uniform $\AC$ substitution.
\end{proof}

For the complexity arguments below, we instead use
a free metabelian cover with torsion-free abelianization.

\section{The Magnus embedding and word flows}
\label{se:Magnus-flows}

Let $M_r=F_r/F_r''$ be the free metabelian group
of rank $r\geq2$ on $X=\{x_1,\ldots,x_r\}$.
Put
\[
T=\langle t_1,\ldots,t_r\rangle\cong\Z^r,
\qquad
R=\Z T\cong\Z[t_1^{\pm1},\ldots,t_r^{\pm1}],
\qquad
B=R^r.
\]
The Magnus embedding
\begin{equation}\label{eq:magnus}
\mu:M_r\hookrightarrow B\rtimes T,
\qquad x_i\longmapsto(e_i,t_i),
\end{equation}
where $(e_i)$ is the standard basis of $B$, uses
the multiplication
\[
(f,t)(g,u)=(f+tg,tu).
\]
Projection onto $T$ gives the abelianization
$\pi:M_r\to T$, and $\mu$ identifies $M_r'$
with an $R$-submodule of $B$.
See~\cite{BMO2010,MVW2019} for applications.

Given a word $w=a_1\cdots a_n$ over
$X^{\pm1}\cup\{1\}$, let $p_k\in\Z^r$ denote
the exponent-sum vector of its length-$k$ prefix,
with $p_0=0$.
Write $t^p=t_1^{p_1}\cdots t_r^{p_r}$ for $p\in\Z^r$.

\begin{lemma}[Prefix-flow formula]\label{lem:flow}
The Magnus image of $w$ is $\mu(w)=(F_w,t^{p_n})$,
where
\begin{equation}\label{eq:flow}
F_w=
\sum_{\substack{k,i\\a_k=x_i}}t^{p_{k-1}}e_i
-
\sum_{\substack{k,i\\a_k=x_i^{-1}}}t^{p_k}e_i.
\end{equation}
Thus $F_w$ is a sum of at most $n$ signed monomials
with exponent vectors in $[-n,n]^r$.
\end{lemma}

\begin{proof}
The formula follows from semidirect-product
multiplication and the identity
$\mu(x_i^{-1})=(-t_i^{-1}e_i,t_i^{-1})$.
\end{proof}

\begin{corollary}\label{cor:flowtc}
For fixed $r$, the map $w\mapsto(p_n,F_w)$ is a
\DLOGTIME-uniform $\TC$ transduction, where $F_w$
is represented by the signed monomial list
in \eqref{eq:flow}, allowing repetitions and
empty positions for identity symbols.
\end{corollary}

\begin{proof}
All prefix exponent sums are computed in parallel
by iterated addition in uniform $\TC$.
The output then follows directly from \eqref{eq:flow}.
\end{proof}

\section{Reduction of subgroup membership to relative module membership}
\label{sec:groupreduction}

We reduce subgroup membership in a fixed finitely
generated metabelian group to relative module membership
over Laurent polynomial rings.

\subsection{The structure of the preimage subgroup}
\label{subsec:preimage}

Let $G$ be a fixed finitely generated metabelian
group and let $H\leq G$ be a fixed finitely
generated subgroup.
Fix a generating list $X=\{x_1,\ldots,x_r\}$
for $G$, with $r\geq2$, adding redundant
generators if necessary.
Consider the canonical epimorphism
\[
\psi:M_r\twoheadrightarrow G,\qquad x_i\mapsto x_i,
\]
and put
\[
D=\ker\psi,\qquad
J=\psi^{-1}(H),\qquad
N=D\cap M_r'.
\]
Thus membership in $H$ reduces to membership in $J$.

We retain the notation $T$, $R$, $B$, and $\pi$
from Section~\ref{se:Magnus-flows}, identifying
$M_r'$ and its subgroups with their Magnus images
in $B$.
Since $D\unlhd M_r$, the subgroup $N$ is an
$R$-submodule of $B$, finitely generated by
Noetherianity of $R$.
Choose $h_1,\ldots,h_p\in J$ whose images generate
$H$, and $d_1,\ldots,d_q\in D$ whose images under
$\pi$ form a basis of $\pi(D)$.
The construction is summarized in the following diagram:
\begin{equation}\label{eq:diagram2}
\begin{tikzpicture}[>=stealth,baseline=(current bounding box.center)]
\node at (3,0) (A1) {$\psi^{-1}(H)$};
\node at (6,0) (A2) {$H$};
\node at (0,-2) (B0) {$\ker(\psi)$};
\node at (3,-2) (B1) {$M_r$};
\node at (6,-2) (B2) {$G$};
\node at (0,-4) (C0) {$\pi(D)$};
\node at (3,-4) (C1) {$\Z^r$};

\node at (-1.2,-2) {$D=$};
\node at (1.8,0) {$J=$};
\node at (3.7,-4) {$=T$};
\node at (-2.4,-4) {$\gp{\pi(d_1),\ldots,\pi(d_q)}=$};
\node at (8.2,0) {$=\gp{\psi(h_1),\ldots,\psi(h_p)}$};

\draw[->>] (B1) -- (B2) node[midway,above] {$\psi$};
\draw[->>] (A1) -- (A2) node[midway,above] {$\psi$};
\draw[right hook->] (A2) -- (B2);
\draw[right hook->] (A1) -- (B1);
\draw[right hook->] (B0) -- (B1);

\draw[->>] (B0) -- (C0) node[midway,right] {$\pi$};
\draw[->>] (B1) -- (C1) node[midway,right] {$\pi$};
\draw[right hook->] (C0) -- (C1);
\end{tikzpicture}
\end{equation}

Put
\[
V=\langle h_1,\ldots,h_p,d_1,\ldots,d_q\rangle.
\]

\begin{lemma}
$J=NV$.
\end{lemma}

\begin{proof}
For $g\in J$, choose
$v\in\langle h_1,\ldots,h_p\rangle$
such that $gv^{-1}\in D$, and then
$d\in\langle d_1,\ldots,d_q\rangle$
such that $\pi(d)=\pi(gv^{-1})$.
Then $gv^{-1}d^{-1}\in N$, so $g\in NV$.
The reverse inclusion follows from $N,V\leq J$.
\end{proof}

Write
\[
V=\langle v_1,\ldots,v_m\rangle,\qquad
L=\pi(V)=\pi(J),\qquad S=\Z[L].
\]
Since $L$ is free abelian of finite rank,
$S$ is a Laurent polynomial ring.

\begin{lemma}\label{le:kernelrelative}
There exist fixed vectors $k_1,\ldots,k_s\in B$
such that
\[
V\cap M_r'=\sum_{j=1}^s S k_j,
\qquad
J\cap M_r'=N+\sum_{j=1}^s S k_j.
\]
\end{lemma}

\begin{proof}
Consider the epimorphism
\[
\beta:\Z^m\twoheadrightarrow L,
\qquad
\varepsilon_i\mapsto\pi(v_i),
\]
and choose a basis $\mathcal A$ of $\ker\beta$.
The subgroup $V\cap M_r'$ is normally generated
in $V$ by
\begin{equation}\label{eq:kernelgens}
[v_i,v_j]\quad(i<j),
\qquad
v_1^{a_1}\cdots v_m^{a_m}
\quad(a\in\mathcal A).
\end{equation}
Indeed, the corresponding words normally generate
the kernel of the natural epimorphism $F_m\to L$,
so their images normally generate $\ker(\pi|_V)$.

Since conjugation by $V$ on $M_r'$ factors through
$L$, this normal closure coincides with the
$S$-module generated by the Magnus vectors
$k_1,\ldots,k_s$ of \eqref{eq:kernelgens}.
Hence
\[
V\cap M_r'=\sum_{j=1}^s S k_j.
\]
Finally, $J=NV$ and $N\leq M_r'$ imply
\[
J\cap M_r'
=N+(V\cap M_r')
=N+\sum_{j=1}^s S k_j.
\qedhere\]
\end{proof}

\subsection{Reduction to submodule membership}
\label{subsec:reduction}

Using the preceding description of $J\cap M_r'$,
we reduce membership in $J$ to a lattice membership
test in the abelianization $T$ followed by a relative
module membership test in $B$.

\begin{proposition}[Reduction to submodule membership]
\label{prop:generalreduction}
There is a \DLOGTIME-uniform $\TC$ transduction
which, given a word $w$ of length $n$ over $X^{\pm1}$,
either correctly rejects $w$ as not representing
an element of $H$, or outputs a vector $f_w\in B$
such that
\begin{equation}\label{eq:exactrelative}
\psi(w)\in H
\quad\Longleftrightarrow\quad
f_w\in N+\sum_{j=1}^s S k_j.
\end{equation}
The vector $f_w$ is represented by $O(n)$ signed
monomials with exponent vectors of magnitude $O(n)$.
\end{proposition}

\begin{proof}
Regard $w$ as a word in $M_r$.
Compute $\pi(w)$ and test whether $\pi(w)\in L$.
Since $L=\pi(J)$, failure implies $w\notin J$.

Fix a basis $\ell_1,\ldots,\ell_d$ of $L$
and lifts $u_1,\ldots,u_d\in V$ satisfying
$\pi(u_i)=\ell_i$.
If the lattice test succeeds, compute the coordinates
$z_1,\ldots,z_d$ such that
\[
\pi(w)=\ell_1^{z_1}\cdots\ell_d^{z_d}.
\]
Lattice membership and coordinate extraction
are computable in uniform $\TC$ using fixed
Smith normal form data.
Since the basis is fixed and the exponent sums
of $w$ are bounded by $n$, we have $|z_i|=O(n)$.
Put
\[
u=u_1^{z_1}\cdots u_d^{z_d},
\qquad
v=wu^{-1}.
\]
Then $u\in V\leq J$ and $v\in M_r'$, so
\[
w\in J
\quad\Longleftrightarrow\quad
v\in J\cap M_r'.
\]

A word representing
$v=w u_d^{-z_d}\cdots u_1^{-z_1}$
is constructed in uniform $\TC$ by repeating fixed
words for $u_i^{\pm1}$ in blocks of length $O(n)$,
with identity padding.
Since $d$ is fixed, the resulting word has length
$O(n)$.
By Corollary~\ref{cor:flowtc}, its Magnus vector
$f_w=F_v$ is computable in uniform $\TC$ and
consists of $O(n)$ signed monomials with exponent
vectors of magnitude $O(n)$.
Finally, Lemma~\ref{le:kernelrelative} gives
\[
\psi(w)\in H
\quad\Longleftrightarrow\quad
w\in J
\quad\Longleftrightarrow\quad
f_w\in N+\sum_{j=1}^s S k_j.
\qedhere\]
\end{proof}

Putting
\[
A=B/N,\qquad
K=\sum_{j=1}^s S(k_j+N),
\]
we obtain a fixed finitely generated $S$-submodule
$K$ of a finitely generated $R$-module $A$,
where $R$ is an affine $S$-algebra.
This is precisely the setting of
Theorem~\ref{thm:relative}.

\section{Uniform arithmetic and fixed-module zero tests}
\label{sec:arithmetic}

We establish uniform complexity bounds for polynomial
arithmetic, polynomiality testing, and zero testing
in fixed finitely generated modules.
Throughout, the number of variables is fixed,
and all input degrees, exponent magnitudes, and
coefficient bit lengths are polynomially bounded.
Rational coefficients are represented by binary
numerators and positive denominators, not necessarily
in lowest terms.

Let $R$ be either $\Q$ or $\Z/p^a$, where $p$
is a fixed prime and $a\geq1$ is fixed.
Put
\[
P=R[u_1,\ldots,u_s],
\]
and let $S$ be the multiplicative set of nonzero
polynomials if $R=\Q$, and primitive polynomials
if $R=\Z/p^a$.
In the latter case, a polynomial is primitive
if at least one of its coefficients is a unit.

\subsection{Polynomial arithmetic}

We first establish that polynomial arithmetic,
with outputs represented by explicit coefficient
arrays, can be performed in uniform $\TC$.

\begin{lemma}\label{lem:polynomial-arithmetic}
Over $\Z$, $\Q$, and $\Z/p^a$, the following
operations on polynomials in a fixed number of
variables are computable in \DLOGTIME-uniform $\TC$:
\begin{enumerate}
\item
Sums and products of polynomially many polynomials.
\item
A fixed number of matrix products of fixed dimensions.
\end{enumerate}
The same holds for Laurent polynomials with
polynomially bounded exponent magnitudes.
\end{lemma}

\begin{proof}
By Section~\ref{sec:encoding}, input polynomials
can be converted to dense coefficient arrays
in uniform $\TC$.
Over $\Z$, Kronecker substitution
\cite[Section~8.4]{GG2003}, with a degree bound
covering the entire product, reduces multivariate
polynomial multiplication to univariate polynomial
multiplication with polynomially bounded degrees.

Let $f_1,\ldots,f_m$ be the resulting univariate
polynomials and write
\[
\prod_{i=1}^m f_i=\sum_j c_jX^j.
\]
Since
\[
\left\|\prod_{i=1}^m f_i\right\|_1
\leq\prod_{i=1}^m\|f_i\|_1,
\]
we can choose $B=2^b$, where $b$ is a fixed
polynomial bound in the input length, such that
$|c_j|<B/2$ for every $j$.
Compute
\[
F=\prod_{i=1}^m f_i(B)
\]
using uniform iterated integer multiplication
\cite[Corollary~6.3]{HAB2002}.
For $j\geq1$, the coefficient $c_j$ is the
centered residue modulo $B$ of
\[
\left\lfloor\frac{F+B^j/2}{B^j}\right\rfloor,
\]
since the contribution of all lower-degree terms
has absolute value less than $B^j/2$.
For $j=0$, take the centered residue of $F$.
All coefficient extractions are performed in
parallel using uniform integer arithmetic.
The degrees and bit lengths of all intermediate
objects are polynomially bounded.

Over $\Q$, clear the denominators of each input
polynomial by taking their product.
The resulting integer numerator polynomials
and common denominators are computed using
uniform iterated arithmetic.
Sums and products then reduce to the corresponding
integer polynomial operations.
No reduction of fractions to lowest terms
is required.
Over $\Z/p^a$, use integer representatives and
reduce the resulting coefficients modulo $p^a$.
Polynomial addition is coefficientwise, and
fixed-dimensional matrix multiplication requires
only a fixed number of polynomial operations.
Laurent polynomial arithmetic reduces to ordinary
polynomial arithmetic by shifting exponent vectors
and recording the corresponding monomial factors.
\end{proof}

\subsection{Powers of fixed matrices}
\label{se:matrix-powers}

The subsequent coordinate extraction algorithms
require computing powers of fixed matrices over
polynomial rings and their localizations.
We establish the required uniform complexity bound
using formal generating functions.

\begin{lemma}\label{lem:matrix-powers}
Let $H\in\Mat_d(S^{-1}P)$ be fixed.
Given a nonnegative integer $n$ whose magnitude
is polynomially bounded in the ambient input
length, one can compute $H^n$ in
\DLOGTIME-uniform $\TC$, represented by a
polynomial numerator matrix and a common
denominator.
The same assertion holds for fixed matrices over
$\Z[u_1,\ldots,u_s]$, with integer polynomial output.
\end{lemma}

\begin{proof}
Suppose first that $H$ has polynomial entries
over $\Z$, $\Q$, or $\Z/p^a$.
The formal identity
\[
\sum_{k\geq0}H^kz^k
=(I-zH)^{-1}
=\frac{\adj(I-zH)}{\det(I-zH)}
\]
expresses $H^n$ as the coefficient of $z^n$.
Write
\[
\det(I-zH)
=1-\sum_{i=1}^c a_i z^{d_i}u^{\gamma_i},
\]
where all data are fixed and $d_i>0$.
By the multinomial theorem, the coefficient of
$z^ku^\alpha$ in the reciprocal denominator is
\[
\sum_{\substack{\nu\in\NN^c\\
\sum_i d_i\nu_i=k\\
\sum_i\nu_i\gamma_i=\alpha}}
\binom{|\nu|}{\nu_1,\ldots,\nu_c}
\prod_{i=1}^c a_i^{\nu_i}.
\]

Since $|\nu|\leq k$ and $c$ is fixed, the sum
ranges over a fixed-dimensional grid of polynomial
size for $k\leq n$.
The index constraints, multinomial coefficients,
powers, and sums are computed in parallel using
uniform iterated arithmetic.
Over $\Z/p^a$, the multinomial coefficients are
computed over $\Z$ before reduction modulo $p^a$.

Multiplication by the fixed numerator
$\adj(I-zH)$ requires only a fixed number of
coefficient shifts and arithmetic operations.
All degrees and coefficient bit lengths are
polynomially bounded.

For general $H\in\Mat_d(S^{-1}P)$, choose a fixed
common denominator $D\in S$ and write
$H=D^{-1}H_0$, where $H_0\in\Mat_d(P)$.
Then
\[
H^n=D^{-n}H_0^n,
\]
and $D^n$ is computed by
Lemma~\ref{lem:polynomial-arithmetic}.
\end{proof}

\subsection{Polynomiality testing}
\label{se:polynomiality}

We use a Kronecker substitution preserving graded
lexicographic order, with $u_1>\cdots>u_s$.
For a degree bound $N\geq1$, put $M=N+1$ and
$L=M^s$, and substitute
\[
u_i\longmapsto X^{L+M^{s-i}}.
\]
Thus
\[
u^\alpha\longmapsto
X^{L|\alpha|+\sum_i\alpha_iM^{s-i}}.
\]
For $|\alpha|\leq N$, the second summand is less
than $L$. Hence the substitution is injective
and preserves graded lexicographic order on
monomials of degree at most $N$.

Denote the resulting univariate polynomial by
$f^*(X)$.
For a nonzero univariate polynomial $F$, put
\[
F^\vee(X)=X^{\deg F}F(X^{-1}).
\]
If $F$ has a unit leading coefficient, then
$F^\vee$ is invertible in $R[[X]]$.

\begin{lemma}[Truncated reciprocals]
\label{lem:truncated-reciprocals}
Fix polynomials $h_1,\ldots,h_k\in P$ with unit
leading coefficients in graded lexicographic order.
Given polynomially bounded nonnegative integers
$m_1,\ldots,m_k,t$ and a polynomially bounded
degree parameter
\[
N\geq\max\{1,\deg h_1,\ldots,\deg h_k\},
\]
one can compute
\[
\left(
\prod_{i=1}^k ((h_i^*)^\vee)^{m_i}
\right)^{-1}
\bmod X^{t+1}
\]
in \DLOGTIME-uniform $\TC$.
\end{lemma}

\begin{proof}
Write
\[
(h_i^*)^\vee=c_i(1-F_i),
\qquad
F_i=\sum_{\ell=1}^{r_i}b_{i,\ell}X^{e_{i,\ell}},
\]
where $c_i\in R^\times$ and $e_{i,\ell}>0$.
The coefficients and numbers of terms are fixed,
while the exponents depend on $N$.

For $m_i>0$, the negative-binomial and multinomial
expansions give
\[
(1-F_i)^{-m_i}
=
\sum_{\nu\in\NN^{r_i}}
\binom{m_i+|\nu|-1}{|\nu|}
\binom{|\nu|}{\nu_1,\ldots,\nu_{r_i}}
\prod_{\ell=1}^{r_i}b_{i,\ell}^{\nu_\ell}
X^{\sum_\ell e_{i,\ell}\nu_\ell}.
\]
For $m_i=0$, the corresponding factor is $1$.

Since all $e_{i,\ell}>0$, only tuples satisfying
$|\nu|\leq t$ contribute to the truncation.
As $r_i$ and $k$ are fixed, the coefficients of
\[
\prod_{i=1}^k c_i^{-m_i}(1-F_i)^{-m_i}
\]
are sums over fixed-dimensional grids of
polynomial size.
As in Lemma~\ref{lem:matrix-powers}, all terms
are computed in parallel using uniform iterated
arithmetic, with combinatorial coefficients
computed over $\Z$ before reduction modulo $p^a$.
Over $\Q$, a common denominator can be chosen
as a polynomially bounded power of a fixed
positive integer.
The indexing conventions of
Section~\ref{sec:encoding} ensure
\DLOGTIME-uniformity.
\end{proof}

\begin{lemma}[Polynomiality testing with unit leading coefficients]
\label{lem:polynomiality-unit}
Fix polynomials $h_1,\ldots,h_k\in P$ with unit
leading coefficients in graded lexicographic order.
Given $A\in P$ and polynomially bounded nonnegative
integers $m_1,\ldots,m_k$, one can decide in
\DLOGTIME-uniform $\TC$ whether
\[
\frac{A}{h_1^{m_1}\cdots h_k^{m_k}}\in P
\]
and compute the quotient whenever it exists.
\end{lemma}

\begin{proof}
Put $E=\prod_i h_i^{m_i}$.
Since $E$ has a unit leading coefficient,
\[
\deg(EQ)=\deg E+\deg Q
\]
for every nonzero $Q\in P$.
Thus any quotient $Q$ satisfying $A=EQ$
has degree at most $\deg A$.

If $A=0$, return $Q=0$.
Otherwise, choose a polynomially bounded degree
parameter $N$ covering $A$, $E$, every possible
quotient, and the product of $E$ with any
polynomial of degree at most $\deg A$.

Apply the Kronecker substitution and put
\[
d=\deg A^*-\deg E^*.
\]
If $d<0$, reject.
Otherwise, compute
\[
V\equiv
(A^*)^\vee((E^*)^\vee)^{-1}
\pmod{X^{d+1}},
\qquad
\widetilde Q(X)=X^dV(X^{-1}),
\]
where $V$ is represented by its unique polynomial
of degree at most $d$.
Since
\[
(E^*)^\vee=\prod_i((h_i^*)^\vee)^{m_i},
\]
Lemmas~\ref{lem:truncated-reciprocals}
and~\ref{lem:polynomial-arithmetic} compute
$\widetilde Q$ in uniform $\TC$.

If $A=EQ$, then
\[
(A^*)^\vee=(E^*)^\vee(Q^*)^\vee,
\]
and $\deg Q^*=d$, so $\widetilde Q=Q^*$.

Decode $\widetilde Q$ as a polynomial $Q$ of
degree at most $\deg A$, rejecting if decoding
fails, and verify $EQ=A$ using
Lemma~\ref{lem:polynomial-arithmetic}.
This verification establishes correctness.
Uniqueness follows from regularity of $E$.
\end{proof}

\begin{proposition}[Polynomiality testing]
\label{pr:polynomiality-testing}
Fix polynomials $g_1,\ldots,g_k\in S$.
Given $A\in P$ and polynomially bounded nonnegative
integers $m_1,\ldots,m_k$, one can decide in
\DLOGTIME-uniform $\TC$ whether
\[
\frac{A}{g_1^{m_1}\cdots g_k^{m_k}}\in P
\]
and compute the quotient whenever it exists.
\end{proposition}

\begin{proof}
For $R=\Q$, the assertion follows directly from
Lemma~\ref{lem:polynomiality-unit}.
Suppose $R=\Z/p^a$.
Every primitive polynomial is regular.
Indeed, if $f$ is primitive and $g\ne0$, write
$g=p^jh$, where $0\leq j<a$ and $h$ is primitive.
Since the reductions of $f$ and $h$ modulo $p$
have nonzero product, $fg\ne0$.
Thus $P$ embeds into $S^{-1}P$.

Write
\[
g_i=g_{i,0}+ph_i,
\]
where $g_{i,0}$ consists of the terms of $g_i$
with unit coefficients.
Then $g_{i,0}$ has a unit leading coefficient.
Since $p^a=0$, the negative-binomial expansion
gives, for $m_i>0$,
\begin{equation}\label{eq:nilpotentseries}
g_i^{-m_i}
=
\sum_{j=0}^{a-1}
(-1)^j\binom{m_i+j-1}{j}
p^jh_i^jg_{i,0}^{-m_i-j}.
\end{equation}

Consequently, putting $D=\prod_i g_i^{m_i}$,
we obtain
\[
\frac{A}{D}=\frac{A_0}{D_0},
\qquad
D_0=\prod_{i:m_i>0}g_{i,0}^{m_i+a-1},
\]
where
\[
A_0=
A\prod_{i:m_i>0}
\left(
\sum_{j=0}^{a-1}
(-1)^j\binom{m_i+j-1}{j}
p^jh_i^jg_{i,0}^{a-1-j}
\right).
\]
Since $a$ and all denominator factors are fixed,
$A_0$ is computable in uniform $\TC$ by
Lemma~\ref{lem:polynomial-arithmetic},
and the exponents in $D_0$ remain polynomially
bounded.
All factors of $D_0$ have unit leading coefficients.
Applying Lemma~\ref{lem:polynomiality-unit}
to $A_0/D_0$ completes the proof.
\end{proof}

\begin{remark}
Suppose $R=\Q$, $A\in\Z[u_1,\ldots,u_s]$, and
$g_1,\ldots,g_k$ have integer coefficients.
Put
\[
C=\prod_{i=1}^k|\operatorname{lc}(g_i)|,
\]
where leading coefficients are taken with respect
to graded lexicographic order.

The reciprocal expansions and quotient-recovery
procedure can be implemented using coefficients
in $\Z[1/C]$, with a common denominator of the
form $C^b$, where $b$ is polynomially bounded
in the input length.
In particular, every recovered polynomial quotient
belongs to $\Z[1/C][u_1,\ldots,u_s]$.
No reduction of fractions to lowest terms is needed.
\end{remark}

\subsection{Zero testing in a fixed module}
\label{se:zero}

Let $T=\Z[x_1,\ldots,x_m]$ be an affine
$\Z$-algebra and let $B$ be a finitely generated
$T$-module with generators $b_1,\ldots,b_r$.
The \emph{zero-testing problem} asks whether
\[
v=\sum_{j=1}^r f_j(x_1,\ldots,x_m)b_j=0
\]
for given polynomials
$f_j\in\Z[X_1,\ldots,X_m]$.

\begin{proposition}\label{pr:zero}
For fixed $T$ and $B$, the zero-testing problem,
with the encoding of Section~\ref{sec:encoding},
belongs to \DLOGTIME-uniform $\TC$.
\end{proposition}

\begin{proof}
Form the $T$-algebra
\[
\widetilde T=
T[t_1,\ldots,t_m]/
(t_i^2-x_it_i+1:1\leq i\leq m).
\]
Since the defining polynomials are monic,
$\widetilde T$ is a free $T$-module with basis
the square-free monomials in the $t_i$.
In particular, the natural map
\[
B\hookrightarrow\widetilde B
=B\otimes_T\widetilde T
\]
is injective.
The defining relations give
\[
t_i^{-1}=x_i-t_i,
\qquad
x_i=t_i+t_i^{-1}.
\]
Hence $\widetilde T$ is a quotient of the
Laurent polynomial ring
\[
\Lambda=\Z[t_1^{\pm1},\ldots,t_m^{\pm1}],
\]
and $\widetilde B$ is generated over $\Lambda$
by $\beta_j=b_j\otimes1$.

By Noetherianity of $\Lambda$, the integer torsion
submodule of $\widetilde B$ is annihilated by
some fixed positive integer $e$.
Choose a fixed integer $a\geq2$ coprime to $e$.
Then the localization map
\[
\widetilde B\hookrightarrow\widetilde B[1/a]
\]
is injective.
Consider the metabelian group
\[
\Gamma=\widetilde B[1/a]\rtimes\Z^{m+1},
\]
where the standard generators $s_1,\ldots,s_m,z$
of $\Z^{m+1}$ act on $\widetilde B[1/a]$ by
multiplication by $t_1,\ldots,t_m,a$, respectively,
using the left-action convention of
Section~\ref{sec:encoding}.
Since the $\beta_j$ generate $\widetilde B$
over $\Lambda$, the group $\Gamma$ is generated
by their images $g_j$ together with
$s_1,\ldots,s_m,z$.

Substituting $x_i=t_i+t_i^{-1}$ expresses the
image of $v$ as a sum of terms
\[
c\,t_1^{\nu_1}\cdots t_m^{\nu_m}\beta_j.
\]
By Lemma~\ref{lem:polynomial-arithmetic},
this expansion is computable in uniform $\TC$
and contains polynomially many terms with
polynomially bounded exponent magnitudes and
coefficient bit lengths.
Write each coefficient in signed base $a$:
\[
c=\sum_{h=0}^q c_ha^h,
\qquad |c_h|<a.
\]
The digits are obtained from the base-$a$
expansion of $|c|$ by attaching the sign of $c$.
They are computed in parallel by integer division.
Since $a$ is fixed and the coefficient bit lengths
are polynomially bounded, so is $q$.

The contribution
$c_ha^ht_1^{\nu_1}\cdots t_m^{\nu_m}\beta_j$
is represented in $\Gamma$ by the word
\[
s_1^{\nu_1}\cdots s_m^{\nu_m}z^h
g_j^{c_h}
z^{-h}s_m^{-\nu_m}\cdots s_1^{-\nu_1}.
\]
Each such word has polynomially bounded length,
and the number of words is polynomially bounded.
Using fixed polynomial-size blocks with identity
padding, their concatenation is constructed in
\DLOGTIME-uniform $\TC$.

By injectivity of
\[
B\hookrightarrow\widetilde B
\hookrightarrow\widetilde B[1/a],
\]
the resulting word represents the identity in
$\Gamma$ if and only if $v=0$ in $B$.
The assertion follows from
Theorem~\ref{thm:wordproblem} and closure under
composition.
\end{proof}

\section{Extracting coordinates near a fixed submodule}
\label{sec:envelopes}

We begin the proof of Theorem~\ref{thm:relative}
by separating coordinate extraction from membership
testing.
We construct fixed finitely generated $S$-modules
containing the image of $K$ and develop uniform
procedures for extracting coordinates, allowing
powers of a fixed integer as denominators in
characteristic zero.
These procedures never reject elements of $K$;
the final membership test is reduced to zero
testing and prime-power divisibility in fixed modules.

Throughout this section, let $S\to R$ be a fixed
homomorphism of affine $\Z$-algebras, let $A$ be
a finitely generated $R$-module, and let $K\leq A$
be a finitely generated $S$-submodule.
Fix $\Z$-algebra generators $x_1,\ldots,x_n$ of $R$
and module generators $b_1,\ldots,b_r$ of $A$.
An input element is represented as
\[
a=\sum_{i=1}^r f_i(x_1,\ldots,x_n)b_i,
\]
with binary integer coefficients and
polynomially bounded exponent magnitudes,
as in Section~\ref{sec:encoding}.
We denote the input length by $\ell_{\mathrm{in}}$.

\subsection{The characteristic-zero case}
\label{se:chi-0}

Put
\[
A_\Q=A\otimes_\Z\Q,
\qquad
a_\Q=a\otimes1.
\]

\begin{lemma}[Coordinate extraction in characteristic zero]
\label{lem:envelopes-rational}
There exist an $S_\Q$-module $E'$, an injective
$S_\Q$-linear homomorphism
\[
\iota':A_\Q\hookrightarrow E',
\]
a finitely generated $S$-submodule $F\leq E'$
containing the image of $K$, and a fixed integer
$e\geq1$ with the following property.
There is a \DLOGTIME-uniform $\TC$ procedure
which, given $a\in A$, either rejects or computes
$N\geq0$ and coefficients $c_1,\ldots,c_h\in S$
satisfying
\[
e^N\iota'(a_\Q)=\sum_{j=1}^h c_jf_j,
\]
where $f_1,\ldots,f_h$ are fixed $S$-generators
of $F$.
The procedure never rejects when $a_\Q$ belongs
to the image of the rationalization
$K_\Q=K\otimes_\Z\Q$ in $A_\Q$.
The exponent $N$, output degrees, and coefficient
bit lengths are polynomially bounded in the
input length.
\end{lemma}

Note that $F$ is automatically integer-torsion-free.

\subsubsection{Primary components and localization}

If $A_\Q=0$, the assertion is immediate.
Otherwise, choose a primary decomposition
\[
0=Q_1\cap\cdots\cap Q_m
\]
in the finitely generated $R_\Q$-module $A_\Q$
and put $A_i=A_\Q/Q_i$.
The quotient maps induce an embedding
\[
\iota:A_\Q\hookrightarrow
\bigoplus_{i=1}^m A_i.
\]
Let $K_i$ denote the image of $K$ in $A_i$.
For each nonzero component $A_i$, put
\[
S_i=S_\Q/\ann_{S_\Q}(A_i),
\qquad
R_i=R_\Q/\ann_{R_\Q}(A_i).
\]
The induced homomorphism $S_i\to R_i$ is
injective.
By the primary property, the nilradical of
$R_i$ is prime, and every element outside it
acts injectively on $A_i$.
Since the nilradical of $S_i$ is the contraction
of that of $R_i$, the same properties hold
for $S_i$.

By Noether normalization
\cite[Lemma~10.115.4]{Stacks}, choose a polynomial
subalgebra
\[
C_i=\Q[u_1,\ldots,u_l]\subseteq S_i
\]
such that $S_i$ is module-finite over $C_i$.
Every nonzero element of $C_i$ acts injectively
on $A_i$, so localization gives an embedding
\[
A_i\hookrightarrow M_i:=A_i\otimes_{C_i}F_i,
\qquad
F_i=\Frac(C_i).
\]

Since $K$ is finitely generated over $S$,
the module $\widetilde K_i=S_iK_i$ is finitely
generated over $S_i$, and hence over $C_i$.
Consequently,
\[
V_i=F_i\widetilde K_i\subseteq M_i
\]
is finite-dimensional over $F_i$.
Put
\[
\mathcal B_i=R_i\otimes_{C_i}F_i.
\]
Since $A_i$ is a finitely generated faithful
$R_i$-module, localization preserves faithfulness.
Thus $\mathcal B_i$ is an affine $F_i$-algebra
acting faithfully on $M_i$.
Moreover, its nilradical is prime, and every
element outside the nilradical acts injectively
on $M_i$.

Applying Noether normalization again, choose
a polynomial subalgebra
\[
D_i=F_i[t_1,\ldots,t_v]\subseteq\mathcal B_i
\]
such that $\mathcal B_i$ is module-finite over
$D_i$.
Every nonzero element of $D_i$ acts injectively
on $M_i$, giving an embedding
\[
M_i\hookrightarrow W_i:=M_i\otimes_{D_i}L_i,
\qquad
L_i=F_i(t_1,\ldots,t_v).
\]
Then $W_i$ is finite-dimensional over $L_i$.
Thus
\[
A_i\subseteq M_i\subseteq W_i,
\qquad
K_i\subseteq V_i\subseteq M_i.
\]
We henceforth work with a single component,
taking $i=1$.

\subsubsection{Computing the image of $a$ in $W_1$}

Write $u=(u_1,\ldots,u_l)$ and
$t=(t_1,\ldots,t_v)$, and fix an identification
\[
W_1=L_1^d,
\qquad
L_1=\Q(u,t).
\]
Let $M_j\in\Mat_d(L_1)$ represent multiplication
by $x_j$, and let $\beta_i\in L_1^d$ be the
image of $b_i$.
Choose a fixed nonzero polynomial $q\in\Z[u,t]$
clearing all denominators:
\[
M_j=q^{-1}\widehat M_j,
\qquad
\beta_i=q^{-1}\widehat\beta_i,
\]
where the numerator matrices and vectors have
integer polynomial entries.

The image $a_1$ of $a$ in $W_1$ is
\begin{equation}\label{eq:coordinates-W1}
a_1=\sum_{i=1}^r f_i(M_1,\ldots,M_n)\beta_i.
\end{equation}

\begin{lemma}\label{lem:coordinates-W1}
There is a \DLOGTIME-uniform $\TC$ procedure
which computes $a_1$ in the form
\[
a_1=q^{-N}P,
\qquad P\in\Z[u,t]^d.
\]
The exponent $N$, numerator degrees, and
coefficient bit lengths are polynomially
bounded in the input length.
\end{lemma}

\begin{proof}
Write $f_i=\sum_\nu c_{i,\nu}x^\nu$ and let
$D$ be the maximum input degree, taking $D=0$
for the zero input.
Setting $N=D+1$, we obtain
\[
P=\sum_{i,\nu}
c_{i,\nu}q^{D-|\nu|}
\widehat M_1^{\nu_1}\cdots
\widehat M_n^{\nu_n}\widehat\beta_i.
\]
The assertion follows from
Lemmas~\ref{lem:matrix-powers}
and~\ref{lem:polynomial-arithmetic},
since the matrices and denominator polynomial
are fixed and the input exponents are
polynomially bounded.
\end{proof}

\subsubsection{Evaluation maps}
\label{se:evaluation-maps}

Fix an $F_1$-basis $v_1,\ldots,v_s$ of $V_1$.
Enlarging the fixed common denominator $q$
and adjusting the numerator matrices and
vectors accordingly, assume that
\[
\widehat v_j=qv_j\in\Z[u,t]^d.
\]
Then $V_1$ and the image of every input element
are contained in
\[
\mathcal D^d,
\qquad
\mathcal D=F_1[t,q^{-1}].
\]

For every $\tau\in F_1^v$ with $q(\tau)\ne0$,
evaluation defines an $F_1$-linear map
\[
\ev_\tau:\mathcal D^d\longrightarrow F_1^d.
\]
Since $F_1$ is infinite, every nonzero element
of $\mathcal D^d$ has a nonzero evaluation
at some point avoiding the zero set of $q$.
Thus the restrictions of these evaluations
to $V_1$ have trivial common kernel.

By successively choosing evaluations that
strictly decrease the dimension of the common
kernel, we obtain fixed points
$\tau^{(1)},\ldots,\tau^{(\ell)}$,
with $\ell\leq s$, such that the combined map
\[
\Phi_1:V_1\hookrightarrow F_1^{\ell d},
\qquad
z\longmapsto
\bigl(\ev_{\tau^{(k)}}(z)\bigr)_{k=1}^\ell
\]
is injective.

\subsubsection{Recovering coordinates in $V_1$}

For $s>0$, let $H_1$ be the matrix with columns
$\Phi_1(v_j)$ and fix a left inverse $J_1$,
so that $J_1H_1=I_s$.

\begin{lemma}[Recovery of rational coordinates]
\label{lem:recover-coordinates}
There exist a fixed nonzero polynomial
$g\in\Z[u]$ and a \DLOGTIME-uniform $\TC$
procedure which determines whether $a_1\in V_1$
and, if so, computes its unique coordinates
\[
a_1=\sum_{j=1}^s\alpha_jv_j,
\qquad
\alpha_j=g^{-M}P_j,
\quad P_j\in\Z[u].
\]
The exponent $M$, numerator degrees, and
coefficient bit lengths are polynomially
bounded in the input length.
\end{lemma}

\begin{proof}
By Lemma~\ref{lem:coordinates-W1}, compute
$a_1=q^{-N}P$, where $P\in\Z[u,t]^d$.
If $V_1=0$, take $g=1$, reject when $P\ne0$,
and return the empty coordinate list otherwise.

Suppose henceforth that $V_1\ne0$ and form
the evaluated vector
\[
y=\bigl(\ev_{\tau^{(k)}}(a_1)\bigr)_{k=1}^\ell
\]
and the candidate coordinate vector
$\alpha=J_1y$.

Choose a fixed nonzero polynomial $g\in\Z[u]$
such that
\[
\tau_j^{(k)}=g^{-1}b_{k,j},
\qquad
q(\tau^{(k)})^{-1}=g^{-1}h_k,
\qquad
J_1=g^{-1}\widehat J_1,
\]
with integer polynomial numerators.
Writing
\[
P(u,t)=\sum_\nu P_\nu(u)t^\nu
\]
and putting $D=\deg_t P$, with $D=0$ if $P=0$,
we obtain
\[
\ev_{\tau^{(k)}}(a_1)
=
g^{-(N+D)}
h_k^N
\sum_\nu
g^{D-|\nu|}P_\nu(u)
\prod_{j=1}^v b_{k,j}^{\nu_j}.
\]
Thus, with $M=N+D+1$, we can compute
\[
\alpha=g^{-M}(P_1,\ldots,P_s)^{\mathsf T},
\qquad P_j\in\Z[u].
\]

Since evaluations need not be injective outside
$V_1$, we verify the identity
\begin{equation}\label{eq:verifyspan}
a_1=\sum_{j=1}^s\alpha_jv_j,
\end{equation}
or, equivalently,
$qg^MP=q^N\sum_{j=1}^sP_j\widehat v_j$
in $\Z[u,t]^d$.
If $a_1\in V_1$, its actual coordinate vector
$\alpha'$ satisfies $y=H_1\alpha'$, and hence
$\alpha=J_1H_1\alpha'=\alpha'$.
Conversely, successful verification implies
$a_1\in V_1$.

All computations use polynomial arithmetic
and powers of fixed polynomials.
The complexity and output bounds follow from
Lemma~\ref{lem:polynomial-arithmetic}.
\end{proof}

\subsubsection{Recovering polynomial coordinates}

Choose a fixed nonzero polynomial $d_1\in\Z[u]$
clearing the coordinate denominators of fixed
$C_1$-generators of $\widetilde K_1$.
Put
\[
w_j=d_1^{-1}v_j,
\qquad
T_1=\bigoplus_{j=1}^s C_1w_j.
\]
Then
\[
K_1\subseteq\widetilde K_1\subseteq T_1\subseteq V_1.
\]

\begin{lemma}[Recovery of polynomial coordinates]
\label{lem:polynomial-coordinates}
There exist a fixed integer $e_1\geq1$ and a
\DLOGTIME-uniform $\TC$ procedure which determines
whether $a_1\in T_1$ and, if so, computes the
unique polynomials
\[
p_j\in\Z[1/e_1][u]
\qquad(1\leq j\leq s)
\]
satisfying
\begin{equation}\label{eq:p_j}
a_1=\sum_{j=1}^s p_jw_j.
\end{equation}
Their degrees and coefficient bit lengths are
polynomially bounded in the input length.
Moreover, there is a fixed polynomial $B$ such
that, for every successful input of length
$\ell_{\mathrm{in}}$,
\[
e_1^{B(\ell_{\mathrm{in}})}p_j\in\Z[u].
\]
\end{lemma}

\begin{proof}
Apply Lemma~\ref{lem:recover-coordinates},
rejecting if $a_1\notin V_1$.
Otherwise, compute its coordinates
$\alpha_j=g^{-M}P_j$.
Since $v_j=d_1w_j$, we have
\[
a_1\in T_1
\quad\Longleftrightarrow\quad
p_j:=\frac{d_1P_j}{g^M}\in\Q[u]
\quad(1\leq j\leq s).
\]
Proposition~\ref{pr:polynomiality-testing}
tests these conditions and computes the
quotients in \DLOGTIME-uniform $\TC$.

Put $e_1=|\operatorname{lc}(g)|$, where the
leading coefficient is taken with respect
to graded lexicographic order.
Since the leading coefficient of $g^M$ is
a unit in $\Z[1/e_1]$, polynomial division
of $d_1P_j$ by $g^M$ can be performed over
$\Z[1/e_1]$.
Whenever the quotient exists over $\Q[u]$,
the remainder is zero, and hence
\[
p_j\in\Z[1/e_1][u].
\]
This argument establishes the denominator
restriction without requiring polynomial
division as an algorithmic step.

The degree and coefficient bit-length bounds
follow from Proposition~\ref{pr:polynomiality-testing}.
Since the reduced coefficient denominators
are supported on the prime divisors of $e_1$,
their bit-length bound implies that
$e_1^{B(\ell_{\mathrm{in}})}p_j\in\Z[u]$
for some fixed polynomial $B$.
\end{proof}

\subsubsection{Construction of the module $F$}

Apply the preceding construction to every
primary component.
If all tests succeed, we obtain
\[
a_i=\sum_{j=1}^{s_i}p_{i,j}w_{i,j},
\qquad
p_{i,j}\in\Z[1/e_i][u_{i,1},\ldots,u_{i,l_i}].
\]

Since each $S_i$ is a quotient of $S_\Q$,
choose a fixed integer $e\geq1$, divisible
by every $e_i$, and fixed elements $s_{i,k}\in S$
such that
\begin{equation}\label{eq:normalization-parameters}
u_{i,k}=e^{-1}s_{i,k}
\qquad\text{in }S_i.
\end{equation}

Write
\[
p_{i,j}=\sum_\nu r_{i,j,\nu}u_i^\nu.
\]
Let $D$ be the maximum output degree and $B$
the maximum bit length of the denominators
in the computed rational representations,
taking both to be zero if all polynomials
are zero.
Every reduced coefficient denominator divides
the corresponding represented denominator
and is supported on the prime divisors of $e$.
Consequently, every reduced coefficient
denominator divides $e^B$.

Setting $N=B+D$, we therefore have
\[
z_{i,j,\nu}:=e^{N-|\nu|}r_{i,j,\nu}\in\Z.
\]
Define
\begin{equation}\label{eq:integral-coordinates}
c_{i,j}=
\sum_\nu z_{i,j,\nu}
\prod_{k=1}^{l_i}s_{i,k}^{\nu_k}\in S.
\end{equation}
By \eqref{eq:normalization-parameters},
\[
e^Na_i=\sum_j c_{i,j}w_{i,j}.
\]

If $r_{i,j,\nu}=a/b$ is the computed rational
representation, then $z_{i,j,\nu}$ is obtained
by the exact integer division
\[
z_{i,j,\nu}=\frac{e^{N-|\nu|}a}{b}.
\]
Thus no reduction of fractions to lowest terms
is required.
Substituting fixed polynomial representatives
of the $s_{i,k}$ gives the coefficients $c_{i,j}$
in uniform $\TC$, with polynomially bounded
degrees and coefficient bit lengths.

Put
\[
E'=\bigoplus_{i=1}^m M_i
\]
and let $\iota':A_\Q\hookrightarrow E'$ be the
composition of the primary embedding and
the localization maps.
Let $\widehat w_{i,j}\in E'$ denote the vector
supported in the $i$-th component with value
$w_{i,j}$.
Fix generators $k_1,\ldots,k_h$ of $K$ and put
\[
F=
\sum_{i,j}S\widehat w_{i,j}
+
\sum_{\nu=1}^h S\iota'((k_\nu)_\Q).
\]
Then $F$ is finitely generated,
integer-torsion-free, and contains the image
of $K$.

For every successful input,
\[
e^N\iota'(a_\Q)
=\sum_{i,j}c_{i,j}\widehat w_{i,j},
\]
giving the required expression in the fixed
generators of $F$.

If $a_\Q$ belongs to the image of $K_\Q$, then
$a_i\in\widetilde K_i\subseteq T_i$ for every $i$,
so no componentwise test rejects.
Since the number of components is fixed,
all computations are performed in parallel
with the required complexity and output bounds.
This proves Lemma~\ref{lem:envelopes-rational}.

\subsection{The bounded-torsion case}

We now establish an analogue of
Lemma~\ref{lem:envelopes-rational} for modules
annihilated by a fixed positive integer.
In this case, coordinates can be recovered
directly over $S$, without introducing
integer denominators.

\begin{lemma}[Coordinate extraction in bounded torsion]
\label{lem:envelopes-torsion}
Suppose that $cA=0$ for some fixed positive
integer $c$.
There exist an $S$-module $C$ with $cC=0$,
an injective $S$-linear homomorphism
\[
\iota:A\hookrightarrow C,
\]
and a finitely generated $S$-submodule
$B\leq C$ containing $\iota(K)$ with the
following property.
There is a \DLOGTIME-uniform $\TC$ procedure
which, given $a\in A$, either rejects or computes
coefficients $c_1,\ldots,c_h\in S$ satisfying
\[
\iota(a)=\sum_{j=1}^h c_jb_j,
\]
where $b_1,\ldots,b_h$ are fixed $S$-generators
of $B$.
The procedure never rejects when $a\in K$.
The output degrees and coefficient bit lengths
are polynomially bounded in the input length.
\end{lemma}

We follow the characteristic-zero construction,
replacing rational function fields by Artinian
principal ideal local rings and vector-space
bases by cyclic decompositions.

\subsubsection{Primary components and localization}

By the Chinese remainder theorem, it suffices
to consider the case $c=p^a$, where $p$ is a
fixed prime and $a\geq1$.

If $A=0$, the assertion is immediate.
Otherwise, choose a primary decomposition
\[
0=\bigcap_{i=1}^m Q_i
\]
in the finitely generated $R$-module $A$,
put $A_i=A/Q_i$, and let $K_i$ denote
the image of $K$ in $A_i$.
The quotient maps induce an embedding
\[
\iota_0:A\hookrightarrow\bigoplus_{i=1}^m A_i.
\]

Fix a nonzero component $A_1$ and put
\[
S_1=S/\ann_S(A_1),
\qquad
R_1=R/\ann_R(A_1).
\]
The induced homomorphism $S_1\to R_1$ is
injective.
Let $p^b$, where $1\leq b\leq a$, be their
common characteristic.

By the primary property, the nilradical of
$R_1$ is prime, and every element outside it
acts injectively on $A_1$.
Contracting this nilradical to $S_1$ shows
that the nilradical $\mathfrak n_1$ of $S_1$
is prime and that every element outside it
acts injectively on $A_1$.
Apply Noether normalization to the affine
$\F_p$-domain $S_1/\mathfrak n_1$ and lift
the normalization parameters to
$u_1,\ldots,u_l\in S_1$.
Then
\[
C_1=(\Z/p^b\Z)[u_1,\ldots,u_l]
\]
is a polynomial subalgebra of $S_1$.
Indeed, every nonzero polynomial over
$\Z/p^b\Z$ has the form $p^jh$, where
$0\leq j<b$ and $h$ is primitive.
By algebraic independence modulo $\mathfrak n_1$,
the element $h(u)$ acts injectively on $A_1$.
Thus $p^jh(u)=0$ would imply $p^jA_1=0$,
contrary to the choice of $b$.
Since integrality lifts across nilpotent ideals
and $S_1$ is finitely generated over $C_1$,
the algebra $S_1$ is module-finite over $C_1$.

Let $\Sigma_1$ be the multiplicative set of
primitive polynomials in $C_1$ and put
\[
F_1=\Sigma_1^{-1}C_1.
\]
Every nonzero element of $F_1$ is a unit times
a power of $p$.
Hence $F_1$ is an Artinian principal ideal
local ring with maximal ideal $pF_1$ and
residue field
\[
k_1=F_1/pF_1=\F_p(u_1,\ldots,u_l).
\]
Since primitive polynomials act injectively
on $A_1$, localization gives an embedding
\[
A_1\hookrightarrow M_1:=A_1\otimes_{C_1}F_1.
\]
Since $K$ is finitely generated over $S$,
the module $\widetilde K_1=S_1K_1$ is finitely
generated over $S_1$, and hence over $C_1$.
Consequently,
\[
V_1=F_1\widetilde K_1\subseteq M_1
\]
is finitely generated over $F_1$.
Fix a cyclic decomposition
\[
V_1=\bigoplus_{j=1}^s F_1v_j,
\qquad
\ann_{F_1}(v_j)=p^{b_j}F_1,
\quad 1\leq b_j\leq b.
\]

Reduction modulo $p^r$ commutes with localization,
and primitive polynomials are regular over
$\Z/p^r\Z$ for $1\leq r\leq b$.
Consequently,
\begin{equation}\label{eq:primitive-localization-contraction}
p^rF_1\cap C_1=p^rC_1
\qquad(0\leq r\leq b).
\end{equation}

For the second normalization, put
\[
\mathcal B_1=\Sigma_1^{-1}R_1.
\]
This is an affine $F_1$-algebra acting faithfully
on $M_1$, with prime nilradical $\mathfrak m_1$.
Elements outside $\mathfrak m_1$ act injectively
on $M_1$.

Apply Noether normalization to the affine
$k_1$-domain $\mathcal B_1/\mathfrak m_1$
and lift the normalization parameters to
$t_1,\ldots,t_v\in\mathcal B_1$.
As in the first normalization, algebraic
independence modulo $\mathfrak m_1$ implies
that every primitive polynomial over $F_1$
acts injectively on $M_1$.
Since $A_1$ embeds into $M_1$, the latter
has exact additive exponent $p^b$.
The same argument as above therefore shows that
\[
D_1=F_1[t_1,\ldots,t_v]
\]
is a polynomial subalgebra of $\mathcal B_1$.
By lifting integrality across the nilpotent
ideal $\mathfrak m_1$, and since $\mathcal B_1$
is finitely generated over $D_1$, we conclude
that $\mathcal B_1$ is module-finite over $D_1$.

Let $\Sigma_2$ be the multiplicative set of
primitive polynomials in $D_1$ and put
\[
L_1=\Sigma_2^{-1}D_1,
\qquad
W_1=M_1\otimes_{D_1}L_1.
\]
Then $L_1$ is an Artinian principal ideal
local ring of characteristic $p^b$, with
residue field $\F_p(u,t)$.
We obtain embeddings
\[
A_1\subseteq M_1\subseteq W_1,
\qquad
K_1\subseteq V_1\subseteq M_1.
\]
Since $W_1$ is finitely generated over $L_1$,
fix a cyclic decomposition
\[
W_1\simeq\bigoplus_{k=1}^d L_1/(p^{a_k}),
\qquad 1\leq a_k\leq b.
\]

Writing
\[
\Lambda=(\Z/p^b\Z)[u,t],
\]
we observe that $L_1$ is also the localization
of $\Lambda$ at its primitive polynomials.
Indeed, clearing denominators in $F_1[t]$
reduces the second localization to inversion
of primitive polynomials in $\Lambda$.

\subsubsection{Computing the image of $a$ in $W_1$}

Let
\[
\pi:L_1^d\twoheadrightarrow W_1
\]
be the natural projection.
By freeness of $L_1^d$, lift multiplication
by $x_j$ to a matrix $M_j\in\Mat_d(L_1)$
satisfying
\begin{equation}\label{eq:lifted-action-torsion}
\pi M_j=\varphi_j\pi,
\end{equation}
where $\varphi_j$ is multiplication by $x_j$
on $W_1$.
Similarly, choose lifts $\beta_i\in L_1^d$
of the images of $b_i$.
Choose a fixed primitive polynomial
$q\in\Lambda$ clearing all denominators:
\[
M_j=q^{-1}\widehat M_j,
\qquad
\beta_i=q^{-1}\widehat\beta_i,
\]
with numerator matrices and vectors over
$\Lambda$.
The image of $a$ in $W_1$ is
\begin{equation}\label{eq:coordinates-W1-torsion}
a_1=\pi\left(
\sum_{i=1}^r f_i(M_1,\ldots,M_n)\beta_i
\right),
\end{equation}
where monomials are evaluated in a fixed order,
since the lifted matrices need not commute.

\begin{lemma}\label{lem:coordinates-W1-torsion}
There is a \DLOGTIME-uniform $\TC$ procedure
which computes $a_1$ in the form
\[
a_1=q^{-N}(P_1,\ldots,P_d),
\qquad
P_k\in(\Z/p^{a_k}\Z)[u,t].
\]
The exponent $N$ and numerator degrees
are polynomially bounded in the input length.
\end{lemma}

\begin{proof}
As in Lemma~\ref{lem:coordinates-W1}, compute
the common numerator using powers of fixed
matrices and polynomial arithmetic.
Reducing the $k$-th coordinate modulo $p^{a_k}$
gives the required representation.
The assertion follows from
Lemmas~\ref{lem:matrix-powers}
and~\ref{lem:polynomial-arithmetic}.
\end{proof}

\subsubsection{Evaluation maps}

Multiplication by $p^{b-a_k}$ embeds
$L_1/(p^{a_k})$ into $L_1$, giving an injective
$L_1$-linear homomorphism
\[
\jmath:W_1\hookrightarrow L_1^d,
\qquad
(z_k)_k\longmapsto(p^{b-a_k}z_k)_k.
\]

Enlarging the fixed primitive denominator $q$
and adjusting the numerator matrices and
vectors accordingly, assume that
\[
\widehat v_j=q\jmath(v_j)\in\Lambda^d.
\]
Then $\jmath(V_1)$ and the image under $\jmath$
of every input element are contained in
\[
\mathcal D^d,
\qquad
\mathcal D=F_1[t,q^{-1}].
\]

To separate $V_1$ by evaluations, it suffices
to separate its socle
\[
V_1[p]=\Set{z\in V_1}{pz=0},
\]
since every nonzero submodule of $V_1$ meets
the socle nontrivially.

By flatness, polynomial extension and
localization preserve the identities
\[
\ann_{\mathcal D}(p)=p^{b-1}\mathcal D,
\qquad
\ann_{\mathcal D}(p^{b-1})=p\mathcal D.
\]
Thus multiplication by $p^{b-1}$ induces an
isomorphism
$\mathcal D/p\mathcal D
\simeq p^{b-1}\mathcal D$,
where
\[
\mathcal D/p\mathcal D
=k_1[t,\overline q^{-1}].
\]
Together with $\jmath$, this gives an injective
$k_1$-linear map
\[
\rho:V_1[p]\hookrightarrow
k_1[t,\overline q^{-1}]^d.
\]
As in the characteristic-zero case, evaluations
at points avoiding the zeros of $\overline q$
separate $\rho(V_1[p])$ over any infinite
extension of $k_1$.
By finite dimensionality, finitely many such
evaluations suffice.

If $k_1$ is infinite, take $k_1'=k_1$.
Otherwise, choose the evaluation points over
an algebraic closure of $k_1$ and let $k_1'$
be a finite extension containing all their
coordinates.

If $k_1'=k_1$, take $F_1'=F_1$.
Otherwise, $k_1'/k_1$ is an extension of
finite fields and hence is simple.
Choose a monic irreducible polynomial
$\overline f\in k_1[X]$ defining this extension
and a monic lift $f\in F_1[X]$.
Put
\[
F_1'=F_1[X]/(f).
\]
Then $F_1'$ is a finite free $F_1$-algebra.
Since $pF_1'$ is nilpotent and
$F_1'/pF_1'\simeq k_1'$,
the algebra $F_1'$ is local with maximal
ideal $pF_1'$.
Lift the chosen evaluation points to
\[
\tau^{(1)},\ldots,\tau^{(\ell)}\in(F_1')^v.
\]
Since each $q(\tau^{(r)})$ is a unit, evaluation
defines an $F_1$-algebra homomorphism
\[
\ev_{\tau^{(r)}}:\mathcal D\longrightarrow F_1'.
\]

By freeness of $F_1'$ over $F_1$, multiplication
by $p^{b-1}$ identifies $k_1'$ with
$p^{b-1}F_1'$.
Under this identification, the combined
evaluation map on $\jmath(V_1[p])$ agrees
with the residue-field evaluations.
It is therefore injective on $V_1[p]$,
and hence on $V_1$.

Expanding in a fixed $F_1$-basis of $F_1'$,
where $h=[k_1':k_1]$, gives an injective
$F_1$-linear homomorphism
\begin{equation}\label{eq:evaluation-map-torsion}
\Phi_1:V_1\hookrightarrow F_1^{h\ell d}.
\end{equation}
The same evaluation formula extends to
$\mathcal D^d$ and can therefore be applied
to $\jmath(a_1)$ for every input element.

\subsubsection{Recovering coordinates in $V_1$}

For $s>0$, put $m_0=h\ell d$ and let
$H_1\in\Mat_{m_0\times s}(F_1)$ be the matrix
with columns $\Phi_1(v_j)$.
By injectivity of $\Phi_1$ and the cyclic
decomposition of $V_1$,
\begin{equation}\label{eq:kernel-H1-torsion}
\ker H_1=\bigoplus_{j=1}^s p^{b_j}F_1.
\end{equation}

Fix a Smith normal form
\[
UH_1Z=\Delta,
\qquad
U\in\GL_{m_0}(F_1),\quad
Z\in\GL_s(F_1),
\]
where the nonzero diagonal entries of $\Delta$
are $p^{r_1},\ldots,p^{r_\kappa}$,
with $0\leq r_j<b$.

\begin{lemma}[Recovery of cyclic coordinates]
\label{lem:recover-coordinates-torsion}
There exist a fixed primitive polynomial
$g\in C_1$ and a \DLOGTIME-uniform $\TC$
procedure which determines whether $a_1\in V_1$
and, if so, computes its unique cyclic coordinates
$\alpha_j\in F_1/(p^{b_j})$, represented in the form
\[
a_1=\sum_{j=1}^s\alpha_jv_j,
\qquad
\alpha_j=g^{-M}P_j,
\]
where
\[
P_j\in(\Z/p^{b_j}\Z)[u].
\]
The exponent $M$ and numerator degrees are
polynomially bounded in the input length.
\end{lemma}

\begin{proof}
If $V_1=0$, take $g=1$ and use
Lemma~\ref{lem:coordinates-W1-torsion}
to test whether $a_1=0$, rejecting if it is
nonzero and returning the empty coordinate
list otherwise.

Suppose henceforth that $V_1\ne0$ and compute
\[
\jmath(a_1)=q^{-N}Q,
\qquad Q\in\Lambda^d,
\]
and form the evaluated vector
\[
y=\bigl(
\ev_{\tau^{(r)}}(\jmath(a_1))
\bigr)_{r=1}^\ell
\in F_1^{m_0},
\]
using the fixed basis of $F_1'$ over $F_1$.
Let $T_{r,k}$ and $J_r$ represent multiplication
by $\tau_k^{(r)}$ and $q(\tau^{(r)})^{-1}$,
respectively, and let $\epsilon$ represent
the identity element of $F_1'$.

Choose a fixed primitive polynomial $g\in C_1$
clearing all denominators:
\[
T_{r,k}=g^{-1}\widehat T_{r,k},
\quad
J_r=g^{-1}\widehat J_r,
\quad
\epsilon=g^{-1}\widehat\epsilon,
\]
and
\[
U=g^{-1}\widehat U,
\qquad
Z=g^{-1}\widehat Z.
\]

Put $D=\deg_t Q$, taking $D=0$ if $Q=0$.
For an entry
\[
Q_k(u,t)=\sum_\nu c_{k,\nu}(u)t^\nu,
\]
the corresponding evaluated coordinate vector
is
\[
g^{-(N+D+1)}
\sum_\nu g^{D-|\nu|}c_{k,\nu}(u)
\widehat J_r^N
\widehat T_{r,1}^{\nu_1}\cdots
\widehat T_{r,v}^{\nu_v}\widehat\epsilon.
\]
Thus we compute
\[
y=g^{-M_0}Y,
\qquad
M_0=N+D+1,
\quad Y\in C_1^{m_0}.
\]

The equation $H_1\alpha=y$ is equivalent to
\[
\Delta\beta=Uy,
\qquad
\alpha=Z\beta.
\]
Writing
\[
Uy=g^{-(M_0+1)}Y',
\qquad Y'=\widehat UY,
\]
we see from
\eqref{eq:primitive-localization-contraction}
that this system is solvable if and only if
\[
Y'_j\in p^{r_j}C_1
\quad(1\leq j\leq\kappa),
\qquad
Y'_j=0
\quad(\kappa<j\leq m_0).
\]

Test these conditions coefficientwise, rejecting
if any fails.
Otherwise, compute $Q'_j\in C_1$ satisfying
$p^{r_j}Q'_j=Y'_j$ by dividing canonical
coefficient representatives by $p^{r_j}$,
and set $Q'_j=0$ for $\kappa<j\leq s$.
This gives a solution
\[
\beta=g^{-(M_0+1)}Q',
\qquad
\alpha=Z\beta=g^{-M}\widetilde P,
\]
where $M=M_0+2$ and $\widetilde P=\widehat ZQ'$.
By \eqref{eq:kernel-H1-torsion}, all solutions
determine the same cyclic coordinates.
As in the characteristic-zero case, verify
\begin{equation}\label{eq:verifyspan-torsion}
a_1=\sum_{j=1}^s\alpha_jv_j
\end{equation}
in $W_1$.
By injectivity of $\jmath$ and regularity
of the denominators, this is equivalent to
\begin{equation}\label{eq:verify-polynomial-torsion}
qg^MQ=q^N\sum_{j=1}^s\widetilde P_j\widehat v_j
\end{equation}
in $\Lambda^d$.
If verification fails, reject.
Otherwise, reduce $\widetilde P_j$ modulo
$p^{b_j}$ to obtain $P_j$.

If $a_1\in V_1$, its actual coordinates solve
the evaluated system, and
\eqref{eq:kernel-H1-torsion} ensures that the
computed solution represents the same element
of $V_1$.
Conversely, successful verification implies
$a_1\in V_1$.

All computations use powers of fixed matrices
and polynomials, polynomial arithmetic, and
coefficientwise division by fixed powers of $p$.
The complexity and output bounds follow from
Lemmas~\ref{lem:matrix-powers}
and~\ref{lem:polynomial-arithmetic}.
\end{proof}

\subsubsection{Recovering polynomial coordinates}

Choose a fixed primitive polynomial $d_1\in C_1$
clearing the cyclic coordinate denominators of
fixed $C_1$-generators of $\widetilde K_1$.
Put
\[
w_j=d_1^{-1}v_j,
\qquad
T_1=\bigoplus_{j=1}^s C_1w_j.
\]
By \eqref{eq:primitive-localization-contraction},
\[
T_1\simeq\bigoplus_{j=1}^s C_1/(p^{b_j}),
\qquad
K_1\subseteq\widetilde K_1\subseteq T_1\subseteq V_1.
\]

\begin{lemma}[Recovery of polynomial cyclic coordinates]
\label{lem:polynomial-coordinates-torsion}
There is a \DLOGTIME-uniform $\TC$ procedure
which determines whether $a_1\in T_1$ and,
if so, computes the unique polynomial cyclic
coordinates
\[
p_j\in(\Z/p^{b_j}\Z)[u]
\qquad(1\leq j\leq s)
\]
satisfying
\begin{equation}\label{eq:polynomial-coordinates-torsion}
a_1=\sum_{j=1}^s p_jw_j.
\end{equation}
The output degrees are polynomially bounded
in the input length.
\end{lemma}

\begin{proof}
Apply Lemma~\ref{lem:recover-coordinates-torsion},
rejecting if $a_1\notin V_1$.
Otherwise, compute its cyclic coordinates
$\alpha_j=g^{-M}P_j$.
Since $v_j=d_1w_j$, we have
\[
a_1\in T_1
\quad\Longleftrightarrow\quad
p_j:=\frac{d_1P_j}{g^M}\in C_1/(p^{b_j})
\quad(1\leq j\leq s).
\]
Proposition~\ref{pr:polynomiality-testing},
applied over $\Z/p^{b_j}\Z$, tests these
conditions and computes the polynomial
quotients.
Uniqueness follows from regularity of primitive
polynomials.
The complexity and degree bounds follow from
the cited results.
\end{proof}

\subsubsection{Construction of the module $B$}

Apply the preceding construction to every
primary component.
If all tests succeed, we obtain
\[
a_i=\sum_{j=1}^{s_i}p_{i,j}w_{i,j},
\qquad
p_{i,j}\in
(\Z/p^{b_{i,j}}\Z)[u_{i,1},\ldots,u_{i,l_i}].
\]
Choose fixed elements $s_{i,k}\in S$ lifting
the normalization parameters $u_{i,k}\in S_i$.
Writing
\[
p_{i,j}=\sum_\nu r_{i,j,\nu}u_i^\nu,
\]
define
\begin{equation}\label{eq:integral-coordinates-torsion}
c_{i,j}=
\sum_\nu\widetilde r_{i,j,\nu}
\prod_{k=1}^{l_i}s_{i,k}^{\nu_k}\in S,
\end{equation}
where $\widetilde r_{i,j,\nu}$ are the canonical
integer representatives of the coefficients.
Since $p^{b_{i,j}}w_{i,j}=0$, we obtain
\begin{equation}\label{eq:S-coordinates-torsion}
a_i=\sum_j c_{i,j}w_{i,j}.
\end{equation}
Substituting fixed polynomial representatives
of the $s_{i,k}$ computes the coefficients
$c_{i,j}$ in uniform $\TC$, with polynomially
bounded degrees and coefficient bit lengths.

Put
\[
C=\bigoplus_{i=1}^m M_i
\]
and let $\iota:A\hookrightarrow C$ be the
composition of the primary embedding and
the localization maps.
Then $p^aC=0$.

Let $\widehat w_{i,j}\in C$ denote the vector
supported in the $i$-th component with value
$w_{i,j}$, and put
\[
B=\sum_{i,j}S\widehat w_{i,j}\subseteq C.
\]
Since $K_i\subseteq T_i$ and the normalization
parameters lift to $S$, we have
$\iota(K)\subseteq B$.
For every successful input,
\[
\iota(a)=\sum_{i,j}c_{i,j}\widehat w_{i,j},
\]
giving the required expression in the fixed
generators of $B$.
If $a\in K$, then $a_i\in K_i\subseteq T_i$
for every $i$, so no componentwise test rejects.
This proves the prime-power case.
For general
\[
c=\prod_{\lambda=1}^q p_\lambda^{a_\lambda},
\]
let $e_\lambda$ be fixed integer representatives
of the Chinese remainder idempotents and put
\[
A^{(\lambda)}=e_\lambda A,
\qquad
K^{(\lambda)}=e_\lambda K.
\]
Apply the prime-power construction to each pair
$(A^{(\lambda)},K^{(\lambda)})$, using the
fixed $R$-generators $e_\lambda b_i$ of
$A^{(\lambda)}$.
The input $e_\lambda a$ is then represented
by the same coefficient polynomials as $a$.
We obtain
\[
\iota_\lambda:A^{(\lambda)}
\hookrightarrow C^{(\lambda)},
\qquad
B^{(\lambda)}\leq C^{(\lambda)}.
\]
Taking
\[
C=\bigoplus_\lambda C^{(\lambda)},
\qquad
B=\bigoplus_\lambda B^{(\lambda)},
\qquad
\iota(a)=
\bigl(\iota_\lambda(e_\lambda a)\bigr)_\lambda
\]
gives the required modules and embedding.
Since the projections and the number of prime
divisors of $c$ are fixed, the componentwise
procedures can be performed in parallel,
preserving all complexity and output bounds.
The case $c=1$ is trivial.
This proves Lemma~\ref{lem:envelopes-torsion}.

\medskip

All primary decompositions, normalization
parameters, cyclic decompositions, evaluation
points, and auxiliary matrices used in this
section depend only on the fixed data
$(S,R,A,K)$.
The input-dependent computations consist of
a fixed number of compositions of
\DLOGTIME-uniform $\TC$ transductions.
In particular, no input-dependent primary
decomposition, normalization, or Smith normal
form is required.

\section{Variable prime-power divisibility in a fixed module}
\label{sec:divisibility}

To recover the integral information lost in the
coordinate extraction procedures of
Section~\ref{sec:envelopes}, we need to test
divisibility by a variable prime power in a fixed
finitely generated module.
Unlike divisibility in a free module over an integer
polynomial ring, this cannot generally be tested
coefficientwise in the given representation.
The main idea is to compute a candidate root in
a fixed larger module and then use
Proposition~\ref{pr:zero} to test whether it belongs
to the original module.

\begin{theorem}\label{thm:divisibility}
Let $S$ be a fixed affine $\Z$-algebra, let $M$ be
a fixed finitely generated $S$-module, and let $p$
be a fixed prime.
Given a polynomial expression for $g\in M$ as in
Section~\ref{sec:encoding} and a unary integer
$r\geq0$, one can decide whether $g\in p^rM$
in \DLOGTIME-uniform $\TC$.
\end{theorem}

\begin{proof}
Fix $\Z$-algebra generators $x_1,\ldots,x_k$ of $S$
and $S$-module generators $\gamma_1,\ldots,\gamma_h$
of $M$.
Write the input element as
\[
g=\sum_{\lambda=1}^h f_\lambda(x)\gamma_\lambda,
\qquad
f_\lambda(X)=\sum_\alpha c_{\lambda,\alpha}X^\alpha,
\]
where $X=(X_1,\ldots,X_k)$,
$x=(x_1,\ldots,x_k)$, and $\alpha\in\NN^k$.
The cases $r=0$ and $M=0$ are immediate.

\medskip\noindent
\textit{Reduction to the $p$-torsion-free case.}
Let $T=\Tor_p M$ be the submodule of elements
annihilated by some power of $p$.
By Noetherianity, $p^cT=0$ for some fixed $c\geq0$.
Since $p^cx\in T$ implies $x\in T$, we have
$T\cap p^cM=0$.
Consequently, for $r\geq c$,
\begin{equation}\label{eq:torsionremove}
g\in p^rM
\quad\Longleftrightarrow\quad
g\in p^cM
\ \text{and}\
\overline g\in p^r(M/T),
\end{equation}
where $\overline g$ denotes the image of $g$
in $M/T$.
Indeed, if $\overline g=p^r\overline x$ and
$g\in p^cM$, then
$g-p^rx\in T\cap p^cM=0$.

For $r<c$, divisibility is a zero test in one
of finitely many fixed quotients $M/p^rM$.
For $r\geq c$, the first condition in
\eqref{eq:torsionremove} is a zero test in
$M/p^cM$, while the second is a divisibility
test in the $p$-torsion-free module $M/T$.
The input polynomials remain unchanged when
passing to these quotients, with the generators
replaced by their images.
Thus Proposition~\ref{pr:zero} reduces the problem
to the case where multiplication by $p$ is
injective on $M$.

\medskip\noindent
\textit{Passage to primary components.}
Choose a minimal primary decomposition
$0=Q_1\cap\cdots\cap Q_a$ in $M$ and put
$M_i=M/Q_i$, giving an embedding
\[
\iota_0:M\hookrightarrow\bigoplus_{i=1}^a M_i.
\]
Put $P_i=\sqrt{\ann_S(M_i)}$ and
$S_i=S/\ann_S(M_i)$.
Since the $P_i$ are associated primes of $M$
and multiplication by $p$ is injective on $M$,
we have $p\notin P_i$.
The nilradical
$\mathfrak p_i=P_i/\ann_S(M_i)$ of $S_i$
is prime, and every element outside it
acts injectively on $M_i$.

Let $g_i$ denote the image of $g$ in $M_i$.
We retain the notation $x_j$ and $\gamma_\lambda$
for the images of the algebra and module generators
in $S_i$ and $M_i$, respectively.
For each component, we construct a fixed finitely
generated $S_i$-module $C_i\supseteq M_i$ on which
$p$ acts injectively, and a uniform procedure
which either rejects or computes a polynomial
expression for $h_i\in C_i$ satisfying
$p^rh_i=g_i$.
The procedure never rejects if $g_i\in p^rM_i$.
Whether these componentwise roots arise from
a common root in $M$ will be tested at the end.

If $P_i+pS=S$, then $p$ is invertible modulo
the nilpotent ideal $\mathfrak p_i$, and hence
in $S_i$.
Take $C_i=M_i$ and $h_i=p^{-r}g_i$.
The computation uses a power of a fixed
polynomial representative of $p^{-1}$ in $S_i$.

\medskip\noindent
\textit{A finite algebra near the fiber modulo $p$.}
Suppose $P_i+pS\ne S$.
Our objective is to recover coordinates in a
finite-rank free module over an integer polynomial
ring, where divisibility can be tested coefficientwise.
Since rationalization would destroy the divisibility
information, we first apply Noether normalization
modulo $p$ and then lift the resulting finite algebra
to characteristic zero.

Apply Noether normalization to the affine
$\F_p$-algebra $S/(P_i+pS)$ and lift the
normalization parameters to
$u_1,\ldots,u_l\in S_i$.
The polynomial algebra
$P=\Z[u_1,\ldots,u_l]$ embeds into $S_i$,
and every nonzero element of $P$ acts
injectively on $M_i$.
Indeed, write a nonzero integer polynomial as
$p^jf$, where $f$ is nonzero modulo $p$.
Algebraic independence of the normalization
parameters modulo $P_i+pS$ implies
$f(u)\notin\mathfrak p_i$, so both $f(u)$
and $p$ act injectively on $M_i$.
In particular, $M_i$ is torsion-free over $P$.

By normalization, $S/(P_i+pS)$ is module-finite
over $P/pP$.
Since the kernel of
$S_i/pS_i\twoheadrightarrow S/(P_i+pS)$
is nilpotent, lifting integrality across
nilpotent ideals shows that $S_i/pS_i$
is module-finite over $P/pP$.
The algebra $S_i$ itself need not be finite over $P$.
However, the finite-neighborhood form of Zariski's
main theorem allows us to obtain a finite algebra
after localizing at a suitable element congruent
to $1$ modulo $p$.

Apply \cite[Lemma~15.11.5]{Stacks}
with base ring $P$, target algebra $S_i$,
and ideal $pP$.
Since $S_i/pS_i$ is finite over $P/pP$,
the theorem supplies an element $b$ in the integral
closure $B'$ of $P$ in $S_i$ satisfying
\[
B'_b=(S_i)_b,\qquad
b\in1+pS_i,\qquad b^2-b\in pB',
\]
where a subscript $b$ denotes localization
at the powers of $b$.
The last two conditions follow from the idempotent
provided by the theorem in $B'/pB'$,
whose image in $S_i/pS_i$ is $1$.

Choose $d\in B'$ such that $b^2-b=pd$
and representations $x_j=a_j/b^{m_j}$,
where $a_j\in B'$ and $m_j\geq0$.
Then the algebra
\[
B=P[b,d,a_1,\ldots,a_k]\subseteq S_i
\]
is module-finite over $P$, since its generators
are integral over $P$, and satisfies
\begin{equation}\label{eq:finitepatch}
B_b=(S_i)_b,\qquad
b=1+ps\quad(s\in S_i),\qquad
b^2-b\in pB.
\end{equation}
The first equality follows because $B_b$
contains every algebra generator $x_j$.
Put
\[
N=\sum_{\lambda=1}^h B\gamma_\lambda\subseteq M_i,
\qquad
F=\Frac(P),\qquad V_i=M_i\otimes_P F.
\]
Then $N$ is a finitely generated torsion-free
$P$-module and $N_b=(M_i)_b$.
Since $M_i$ is torsion-free over $P$,
we identify it with its image in $V_i$,
on which the action of $S_i$ extends naturally.

Since $b=1+ps$ and $P_i+pS\ne S$,
we have $b\notin\mathfrak p_i$.
Thus multiplication by $b$ is injective on $M_i$
and hence invertible on the finite-dimensional
$F$-vector space $N\otimes_P F$.
It follows that
\[
N\otimes_P F
\subseteq V_i
\subseteq (V_i)_b
=(N\otimes_P F)_b
=N\otimes_P F.
\]
Hence $V_i=N\otimes_P F$ is finite-dimensional.
Clearing the coordinate denominators of fixed
$P$-generators of $N$ in an $F$-basis of $V_i$,
choose an identification $V_i=F^t$ with
$N\subseteq P^t$, and denote the resulting
embedding by $j:N\hookrightarrow P^t$.

Let $e_1,\ldots,e_t$ be the standard basis
of $F^t$ and put
\begin{equation}\label{eq:divisibility-envelope}
C_i=M_i+\sum_{j=1}^t S_i e_j\subseteq V_i.
\end{equation}
Then $C_i$ is a fixed finitely generated
$S_i$-module containing both $M_i$ and $P^t$,
and multiplication by $p$ is injective on $C_i$.
The inclusion $N\subseteq P^t$ allows us to
compute candidate roots by coefficientwise division.

\medskip\noindent
\textit{Root extraction.}
Let $D$ be the maximum total degree of the
input polynomials, taking $D=0$ for zero input,
and put
\[
m=D\max\{0,m_1,\ldots,m_k\}.
\]
Using the fixed representations
$x_j=a_j/b^{m_j}$, we obtain
\[
g_i=n/b^m,\qquad n\in N,
\]
where $n=b^mg_i$ is computed using
\[
b^mx^\alpha
=
b^{m-\sum_jm_j\alpha_j}
\prod_{j=1}^k a_j^{\alpha_j}.
\]
All exponents on the right-hand side
are nonnegative.

Since localization at $b$ may introduce
divisibility not present in $N$, we cannot
simply test whether $n\in p^rN$.
Instead, we construct an element $n_r\in N$
which is congruent to $g_i$ modulo $p^rM_i$
and whose divisibility can be tested before
localization.

For $R\geq1$, define
\begin{equation}\label{eq:selector}
Q_R(X)=
\sum_{\nu=R}^{2R-1}
\binom{2R-1}{\nu}
X^\nu(1-X)^{2R-1-\nu}.
\end{equation}
By the binomial theorem,
\[
X^R\mid Q_R(X),
\qquad
(1-X)^R\mid1-Q_R(X).
\]
Set $R=r+m$ and put
\begin{equation}\label{eq:rootnumerator}
n_r=Q_R(b)g_i
=\frac{Q_R(b)}{b^m}n\in N.
\end{equation}
The last inclusion follows from $X^m\mid Q_R(X)$.
Moreover, since $1-b=-ps$, we have
$1-Q_R(b)\in p^RS_i$, and hence
$g_i-n_r\in p^rM_i$.

The choice $R=r+m$ ensures that after cancellation
of the denominator $b^m$, an additional factor
$b^r$ remains.
This factor controls the effect of localization.

We claim that
\begin{equation}\label{eq:patchdiv}
g_i\in p^rN_b
\quad\Longleftrightarrow\quad
n_r\in p^rN.
\end{equation}
Since $b(1-b)\in pB$, multiplication by
$b^r(1-b)^r$ annihilates $N/p^rN$.
On its $b$-power torsion submodule
\[
T_b=\Set{\overline x\in N/p^rN}
{b^j\overline x=0\text{ for some }j\geq0},
\]
multiplication by $1-b$ is invertible, with
inverse given elementwise by a finite geometric sum.
Consequently, $b^rT_b=0$.

If $g_i\in p^rN_b$, the class of $n$
in $N/p^rN$ belongs to $T_b$, since $T_b$
is the kernel of localization at $b$.
As $X^r$ divides $Q_R(X)/X^m$,
it follows that $n_r\in p^rN$.
Conversely, if $n_r\in p^rN$, then
$g_i=n_r+(1-Q_R(b))g_i\in p^rN_b$,
since $1-Q_R(b)\in p^rS_i$ and
$N_b=(M_i)_b$.
This proves \eqref{eq:patchdiv}.

In particular, $g_i\in p^rM_i$ implies
$j(n_r)\in p^rP^t$.
Test this condition coefficientwise,
rejecting if any coefficient of $j(n_r)$
is not divisible by $p^r$.
Otherwise, compute
\[
v_i=\frac{j(n_r)}{p^r}\in P^t.
\]
Under the identification $V_i=F^t$,
this gives $p^rv_i=n_r$.
The vector $v_i$ belongs to $C_i$ but need not
belong to $N$.

To correct this root, use $1-b=-ps$ and
the binomial theorem to obtain
\begin{align}
\delta_i
&=\frac{1-Q_R(b)}{p^r}g_i
\label{eq:rootcorrection}\\
&=
\sum_{\nu=0}^{R-1}
\binom{2R-1}{\nu}
b^\nu(-s)^{2R-1-\nu}
p^{2R-1-\nu-r}g_i
\in M_i.
\notag
\end{align}
All exponents of $p$ are nonnegative,
since $2R-1-\nu-r\geq m$.
Thus the correction can be computed without
division in $M_i$.
Consequently, $h_i=v_i+\delta_i\in C_i$
satisfies
\[
p^rh_i=n_r+(1-Q_R(b))g_i=g_i.
\]
The procedure therefore never rejects if
$g_i\in p^rM_i$ and, whenever it succeeds,
produces the unique root of $g_i$ in $C_i$.

\medskip\noindent
\textit{Complexity of root extraction.}
As in Section~\ref{sec:envelopes}, arithmetic
in a fixed finite module is implemented using
powers of fixed polynomial matrices.
Fix $P$-module generators
$\eta_1,\ldots,\eta_q$ of $N$ and the
associated surjection $\rho:P^q\twoheadrightarrow N$.
For each fixed element $a\in B$, multiplication
by $a$ on $N$ lifts to a polynomial matrix
$T_a\in\Mat_q(P)$ satisfying $\rho T_a=a\rho$:
its $\mu$-th column is a fixed preimage
of $a\eta_\mu$ under $\rho$.
Fix such matrices for
$b,1-b,a_1,\ldots,a_k$, and vectors
$\xi_\lambda\in P^q$ with
$\rho(\xi_\lambda)=\gamma_\lambda$.
The lifted matrices need not commute,
so products are evaluated in a fixed order.

Compute the polynomial vectors
\begin{align*}
\xi_n
&=
\sum_{\lambda,\alpha}
c_{\lambda,\alpha}
T_b^{m-\sum_jm_j\alpha_j}
T_{a_1}^{\alpha_1}\cdots
T_{a_k}^{\alpha_k}\xi_\lambda,\\
\xi_{n_r}
&=
\sum_{\nu=R}^{2R-1}
\binom{2R-1}{\nu}
T_b^{\nu-m}
T_{1-b}^{2R-1-\nu}\xi_n.
\end{align*}
These satisfy $\rho(\xi_n)=n$ and
$\rho(\xi_{n_r})=n_r$, respectively,
by the expressions for $b^mx^\alpha$
and $Q_R(b)/b^m$.
In particular, all matrix exponents are
nonnegative, and no matrix inversion or
polynomial division is required.

Let $J\in\Mat_{t\times q}(P)$ be the fixed
matrix with columns $j(\eta_\mu)$.
Then
\[
j(n_r)=J\xi_{n_r},
\]
giving the coordinates of $j(n_r)$ explicitly
as integer polynomials.

By the input encoding and the unary
representation of $r$, the parameters
$D$, $m$, and $R$ are polynomially bounded.
The expressions above contain polynomially many
summands, each involving a fixed number of
powers of fixed-dimensional polynomial matrices.
Thus Lemmas~\ref{lem:matrix-powers}
and~\ref{lem:polynomial-arithmetic}, together
with uniform integer arithmetic, compute
$\xi_n$, $\xi_{n_r}$, and $j(n_r)$ in uniform
$\TC$, with polynomially bounded degrees
and coefficient bit lengths.

Compute $p^r$ and test divisibility of
all coefficients of $j(n_r)$ by $p^r$
in parallel using uniform integer division.
If successful, coefficientwise division
produces the polynomial coordinates
$v_{i,1},\ldots,v_{i,t}\in P$ of $v_i$.

To express $h_i$ in the fixed generators
$\gamma_1,\ldots,\gamma_h,e_1,\ldots,e_t$
of $C_i$, choose fixed polynomial representatives
of $u_1,\ldots,u_l,b,s$ in the algebra
generators $x_j$.
Substituting these representatives for
the normalization parameters converts
$v_{i,j}$ into a polynomial
$\widetilde v_{i,j}\in\Z[X_1,\ldots,X_k]$.

Let $A_r(X)$ be the polynomial obtained
from the multiplier of $g_i$ in
\eqref{eq:rootcorrection} by substituting
the fixed polynomial representatives of
$b$ and $s$.
Then
\[
h_i=
\sum_{\lambda=1}^h
(A_rf_\lambda)(x)\gamma_\lambda
+
\sum_{j=1}^t\widetilde v_{i,j}(x)e_j.
\]
Thus the output consists of the $h+t$
coefficient polynomials
\[
A_rf_1,\ldots,A_rf_h,
\widetilde v_{i,1},\ldots,\widetilde v_{i,t}.
\]
All substitutions involve powers of fixed
polynomials with polynomially bounded exponents.
Hence these expressions are computable in
uniform $\TC$ by
Lemma~\ref{lem:polynomial-arithmetic},
with polynomially bounded degrees and
coefficient bit lengths.

In the $p$-invertible case, if $\theta_i(X)$
is a fixed polynomial representing $p^{-1}$
in $S_i$, the output polynomials are simply
$\theta_i^rf_\lambda$.

All algebraic constructions and auxiliary
matrices depend only on $(S,M,p)$.
The input-dependent computations consist
of a fixed number of uniform $\TC$ stages,
with intermediate outputs padded according
to Section~\ref{sec:encoding}.

\medskip\noindent
\textit{The final membership test.}
The componentwise constructions give an
injective $S$-linear homomorphism
\[
\iota:M\hookrightarrow C:=\bigoplus_{i=1}^a C_i,
\]
where $C$ is a fixed finitely generated
$S$-module on which multiplication by $p$
is injective.
If any componentwise procedure rejects,
reject.
Otherwise, the computed element $h=(h_i)_i$
satisfies $p^rh=\iota(g)$.
Its polynomial expression in the fixed
generating list of $C$ is obtained by
concatenating the componentwise outputs.

By uniqueness of roots in $C$ and injectivity
of $\iota$,
\[
g\in p^rM
\quad\Longleftrightarrow\quad
h\in\iota(M).
\]
Indeed, if $g=p^rx$, then $h=\iota(x)$ by
uniqueness of roots.
Conversely, if $h=\iota(x)$, then
$\iota(g)=\iota(p^rx)$, so $g=p^rx$.
The latter condition is a zero test in the
fixed finitely generated $S$-module $C/\iota(M)$,
using the computed polynomial expression
and the images of the generators of $C$.
Since the number of components is fixed,
their computations are performed in parallel.
Proposition~\ref{pr:zero}, the initial reduction
\eqref{eq:torsionremove}, and closure under
composition complete the proof.
\end{proof}

In the next section, we combine
Theorem~\ref{thm:divisibility} with the coordinate
extraction procedures of Section~\ref{sec:envelopes}
to recover the integral information and complete
the proof of the relative membership theorem.

\section{The integral relative theorem}
\label{sec:assembly}

We now combine the coordinate extraction procedures
of Section~\ref{sec:envelopes} with the prime-power
divisibility algorithm of Section~\ref{sec:divisibility}
to prove Theorem~\ref{thm:relative}, and then deduce
our main result on subgroup membership.
The applications of the relative membership theorem
to commutative algebra are established in
Section~\ref{sec:commutative-applications}.

\subsection{Proof of Theorem~\ref{thm:relative}}

Choose a polynomial ring
$\widetilde S=\Z[z_1,\ldots,z_d]$
and a surjective homomorphism
$\widetilde S\twoheadrightarrow S$.
Via this homomorphism, $R$ is an affine
$\widetilde S$-algebra, and $K$ is finitely
generated over $\widetilde S$.
The input representation and the membership
problem remain unchanged.
Thus, replacing $S$ by $\widetilde S$, we may
assume that $S$ is integer-torsion-free.

\medskip\noindent
\textit{Reduction to scaled submodule membership.}
By Noetherianity, the integer torsion submodule
$T$ of the finitely generated $R$-module $A$
is annihilated by a fixed positive integer $c$.
Since $ca\in T$ implies $a\in T$, we have
$T\cap cA=0$.
As $T$ is the kernel of the rationalization map
$A\to A_\Q$, the natural map
\begin{equation}\label{eq:rationaltorsion}
A\hookrightarrow A_\Q\oplus A/cA
\end{equation}
is injective.

Let $a\in A$ be the input element.
Apply Lemmas~\ref{lem:envelopes-rational}
and~\ref{lem:envelopes-torsion} to its two
components in \eqref{eq:rationaltorsion},
using the corresponding images of $K$.
If either procedure rejects, then $a\notin K$.
Otherwise, the resulting embeddings identify
$a$ with an element $(a_0,a_1)\in F[1/e]\oplus B$
and $K$ with its image in $F\oplus B$, where
$F$ and $B$ are fixed finitely generated
$S$-modules, $F$ is integer-torsion-free,
and $e\geq1$ is a fixed integer.
The procedures compute polynomial expressions
for $e^Na_0$ and $a_1$, with $N$ polynomially
bounded in the input length.

It is important to retain the image of $K$
in the direct sum, rather than to test membership
in its two projections independently.
Moreover, multiplication by $e^N$ may destroy
information in the bounded-torsion module $B$.
To avoid this, we lift the second coordinate
to a free $S$-module before scaling.
Let $\pi:U=S^q\twoheadrightarrow B$ be the
surjection determined by the chosen generators
of $B$, and let $u\in U$ be the lift of $a_1$
given by its computed coefficients.
Put $E=F\oplus U$ and let
\[
L=(\id_F\oplus\pi)^{-1}(K)\leq E.
\]
Then $E$ is a fixed finitely generated
integer-torsion-free $S$-module.
By Noetherianity, $L$ is also finitely generated
over $S$.

Since $a_0\in F$ whenever $a\in K$,
injectivity of the embeddings and the definition
of $L$ give
\begin{equation}\label{eq:integrallift}
a\in K
\quad\Longleftrightarrow\quad
x:=(a_0,u)\in L,
\end{equation}
where we regard $L$ as a submodule of $E[1/e]$.

The coordinate extraction procedures provide
a polynomial expression for
\[
g=e^Nx=(e^Na_0,e^Nu)\in E.
\]
Since multiplication by $e^N$ is injective
on $E[1/e]$, we obtain
\begin{equation}\label{eq:scaledtarget}
a\in K
\quad\Longleftrightarrow\quad
g\in e^NL.
\end{equation}
Thus it remains to test membership in a variable
multiple of a fixed submodule.

\medskip\noindent
\textit{Saturation and adjunction of roots.}
Consider the ascending chain of submodules
$(L:e^j)$ of $E$, where
\[
(L:e^j)=\Set{z\in E}{e^jz\in L}.
\]
By Noetherianity, this chain stabilizes.
Consequently, the saturation
\[
L^{\rm sat}=(L:e^\infty)
=\bigcup_{j\geq0}(L:e^j)
\]
satisfies $e^hL^{\rm sat}\subseteq L$ for some
fixed $h\geq0$.
Membership in $L^{\rm sat}$ determines whether
some power of $e$ sends an element into $L$.
To recover membership in the specific multiple
$e^NL$, we construct a fixed larger module
by adjoining formal $e^h$-th roots of the
generators of $L$.
Choose generators $k_1,\ldots,k_m$ of $L$ and put
\[
M=(E\oplus S^m)/
\langle e^hb_j-k_j:1\leq j\leq m\rangle_S,
\]
where $b_1,\ldots,b_m$ is the standard basis
of $S^m$.

The natural map $E\to M$ is injective.
Indeed, if an element of $E$ is an $S$-linear
combination of the defining relations, then
comparison of the $S^m$-coordinates gives
$e^hs_j=0$ for every coefficient $s_j$.
Since $S$ is integer-torsion-free, every
$s_j$ is zero.

Identifying $E$ with its image in $M$, the
relations $e^hb_j=k_j$ immediately give
\begin{equation}\label{eq:rootadjunction}
e^{N+h}M=e^{N+h}E+e^NL.
\end{equation}
In particular, $e^{N+h}M\subseteq E$.
We claim that
\[
e^NL=L^{\rm sat}\cap e^{N+h}M.
\]
The inclusion from left to right follows from
\eqref{eq:rootadjunction} and $L\subseteq L^{\rm sat}$.
Conversely, suppose that
\[
e^N\ell+e^{N+h}z\in L^{\rm sat},
\qquad \ell\in L,\quad z\in E.
\]
Then $e^{N+h}z\in L^{\rm sat}$, and hence
$z\in L^{\rm sat}$ by saturation.
It follows that $e^hz\in L$, so
\[
e^N\ell+e^{N+h}z
=e^N(\ell+e^hz)\in e^NL.
\]
This proves the claim.
Consequently,
\[
g\in e^NL
\quad\Longleftrightarrow\quad
g\in L^{\rm sat}
\ \text{and}\
g\in e^{N+h}M.
\]
The first condition is a zero test in the
fixed finitely generated $S$-module
$E/L^{\rm sat}$.
The second is a divisibility test in the
fixed finitely generated $S$-module $M$.

Although adjoining roots may introduce integer
torsion into $M$, this causes no difficulty,
since Theorem~\ref{thm:divisibility} applies
to arbitrary finitely generated modules over
affine $\Z$-algebras.

\medskip\noindent
\textit{Complexity.}
Write
\[
e=\prod_{i=1}^t p_i^{a_i}.
\]
Since the prime-power factors are pairwise
coprime, the Chinese remainder theorem gives
\[
g\in e^{N+h}M
\quad\Longleftrightarrow\quad
g\in p_i^{a_i(N+h)}M
\quad\text{for all }i.
\]
For $e=1$, the conjunction is empty.

The expression for $g=(e^Na_0,e^Nu)$ is
computable in uniform $\TC$, with polynomially
bounded degrees and coefficient bit lengths.
The same expression represents the image of $g$
in $E/L^{\rm sat}$ and in $M$, using the images
of the fixed generators of $E$.
No coordinate extraction in $L$ or $L^{\rm sat}$
is required.

All modules, saturation data, primes $p_i$,
and integers $e,h,a_i$ are fixed.
Since $N$ is polynomially bounded, all
divisibility exponents $a_i(N+h)$ admit
polynomial-size unary representations.
By Proposition~\ref{pr:zero} and
Theorem~\ref{thm:divisibility}, the remaining
zero and divisibility tests are computable
in uniform $\TC$.
The number of tests is fixed, and closure
under composition completes the proof.
\qed

\subsection{Proof of Theorem~\ref{thm:main}}

Apply Proposition~\ref{prop:generalreduction},
rejecting if the lattice membership test fails.
Otherwise, apply Theorem~\ref{thm:relative} with
\[
A=R^r/N,\qquad
S=\Z[L],\qquad
K=\sum_j S(k_j+N).
\]
A fixed basis of $L$ identifies $S$ with a
Laurent polynomial ring, and $R=\Z[\Z^r]$
is an affine $S$-algebra.
The module $A$ is finitely generated over $R$,
and $K$ is finitely generated over $S$.

The representation of the vector produced by
Proposition~\ref{prop:generalreduction} satisfies
the encoding requirements of
Theorem~\ref{thm:relative}.
Correctness follows from \eqref{eq:exactrelative},
and closure under composition gives the claimed
\DLOGTIME-uniform $\TC$ bound.
\qed

\section{Applications to commutative algebra}
\label{sec:commutative-applications}

We now prove the corollaries stated in
Section~\ref{subsec:commutative-applications}.
Throughout this section, $k$ is $\Z$, $\Q$,
or a fixed finite field.
All algebraic data are fixed, and input elements
are represented by polynomial expressions in
fixed algebra and, where appropriate, module
generators, with the coefficient encoding and
exponent bounds specified in
Section~\ref{subsec:commutative-applications}.

\subsection{Proof of Corollary~\ref{cor:subalgebra}}

Suppose first that $k=\Z$ or that $k$ is a finite
field.
Then $S$ and $R$ are affine $\Z$-algebras.
Taking
\[
A=R,\qquad K=S\cdot1,
\]
we obtain precisely the setting of
Theorem~\ref{thm:relative}.
For a finite field, coefficients are converted
to fixed integer polynomial expressions in
$\Z$-algebra generators of $k$.
This preserves the required encoding bounds.

Now suppose that $k=\Q$.
Fix algebra generators
\[
S=\Q[s_1,\ldots,s_m],
\qquad
R=\Q[x_1,\ldots,x_n],
\]
and put
\[
S_0=\Z[s_1,\ldots,s_m],
\qquad
R_0=\Z[s_1,\ldots,s_m,x_1,\ldots,x_n].
\]
Then $R_0$ is an affine $S_0$-algebra, and
rationalization gives
\[
(S_0)_\Q\cong S,\qquad
(R_0)_\Q\cong R.
\]

Given an input element $f\in R$, take the
product $D$ of the denominators of its coefficients
and compute the integer polynomial expression
representing
\[
a=Df\in R_0.
\]
This is a uniform $\TC$ computation by iterated
integer multiplication and exact division.
Since $D$ is nonzero, we have
\[
f\in S
\quad\Longleftrightarrow\quad
a_\Q\in(S_0)_\Q.
\]

Apply the construction of
Lemma~\ref{lem:envelopes-rational}
with
\[
A=R_0,\qquad K=S_0\cdot1.
\]
By Lemma~\ref{lem:envelopes-rational},
the procedure never rejects when $a_\Q$
belongs to the image of $K_\Q$.

If the procedure rejects, then $f\notin S$.
Otherwise, it produces an integer $N\geq0$
and a polynomial expression for
\[
g=e^N\iota'(a_\Q)\in F,
\]
where $F$ is a fixed finitely generated
$S_0$-module containing
\[
J=\iota'(S_0).
\]

Since $\iota'$ is injective and $\Q$-linear,
and since $e^N$ is nonzero, we have
\[
a_\Q\in(S_0)_\Q
\quad\Longleftrightarrow\quad
g\in\Q J.
\]
Here $\Q J$ denotes the $\Q$-linear span of $J$
in the ambient module $E'$.

For $g\in F$, membership in $\Q J$ is equivalent
to the existence of a positive integer $d$
such that $dg\in J$.
Equivalently, the image of $g$ in $F/J$
belongs to its integer torsion submodule $T$.
Thus, putting
\[
U=(F/J)/T,
\]
we obtain
\[
f\in S
\quad\Longleftrightarrow\quad
g=0\text{ in }U.
\]

The module $U$ is a fixed finitely generated
$S_0$-module.
By Proposition~\ref{pr:zero}, the final zero
test belongs to \DLOGTIME-uniform $\TC$.
All intermediate representations have
polynomially bounded degrees and coefficient
bit lengths.
Closure under composition completes the proof.
\qed

\subsection{Relative module membership over $k$}

For the remaining applications, we need the
analogue of Theorem~\ref{thm:relative} over $k$.
It follows from
Corollary~\ref{cor:subalgebra}
by passing to square-zero extensions.

\begin{lemma}\label{lem:relative-over-k}
Let $S\subseteq R$ be fixed affine $k$-algebras,
let $A$ be a fixed finitely generated $R$-module,
and let $K\leq A$ be a fixed finitely generated
$S$-submodule.
Then membership in $K$ is decidable in
\DLOGTIME-uniform $\TC$, with the encoding
conventions of this section.
\end{lemma}

\begin{proof}
The additive group $R\oplus A$ becomes a
commutative $k$-algebra with multiplication
\[
(r,a)(r',a')=(rr',ra'+r'a).
\]
We denote this square-zero extension by
$\widehat R=R\ltimes A$.
Similarly, $\widehat S=S\ltimes K$ is a
$k$-subalgebra of $\widehat R$.

If $x_1,\ldots,x_n$ generate $R$ as a
$k$-algebra and $b_1,\ldots,b_h$ generate
$A$ as an $R$-module, then
\[
(x_1,0),\ldots,(x_n,0),
(0,b_1),\ldots,(0,b_h)
\]
generate $\widehat R$ as a $k$-algebra.
The analogous observation for $S$ and $K$
shows that $\widehat S$ is also affine.

For an input element
\[
a=\sum_{j=1}^h f_j(x_1,\ldots,x_n)b_j,
\]
the expression
\[
\sum_{j=1}^h
f_j((x_1,0),\ldots,(x_n,0))(0,b_j)
\]
represents $(0,a)$ in $\widehat R$.
This conversion preserves the encoding bounds
and is computable in uniform $\TC$.

Since
\[
a\in K
\quad\Longleftrightarrow\quad
(0,a)\in\widehat S,
\]
the assertion follows from
Corollary~\ref{cor:subalgebra}.
\end{proof}

\subsection{Proof of Corollary~\ref{cor:ideal-powers}}

We encode the variable powers of the ideals
as homogeneous components of a fixed
multigraded algebra.

Let $t_1,\ldots,t_s$ be commuting indeterminates
and consider the multi-Rees algebra
\[
S=R[I_1t_1,\ldots,I_st_s]
\subseteq R[t_1,\ldots,t_s].
\]
Since $R$ is Noetherian, each $I_i$ is finitely
generated, and hence $S$ is an affine $k$-algebra.

Writing
\[
I^\alpha=I_1^{\alpha_1}\cdots I_s^{\alpha_s},
\qquad
t^\alpha=t_1^{\alpha_1}\cdots t_s^{\alpha_s},
\]
we have
\[
S=\bigoplus_{\alpha\in\NN^s}I^\alpha t^\alpha.
\]

Consider the finitely generated
$R[t_1,\ldots,t_s]$-module
\[
A=M[t_1,\ldots,t_s]
\]
and its $S$-submodule
\[
K=\bigoplus_{\alpha\in\NN^s}I^\alpha M t^\alpha.
\]
If $b_1,\ldots,b_h$ generate $M$ over $R$,
then the same elements generate $K$ over $S$.
Indeed, the homogeneous component of degree
$\alpha$ of $\sum_j Sb_j$ is precisely
$I^\alpha M t^\alpha$.

Consequently, for $\nu=(n_1,\ldots,n_s)$,
\[
g\in I_1^{n_1}\cdots I_s^{n_s}M
\quad\Longleftrightarrow\quad
gt^\nu\in K.
\]

All algebras, modules, and generating lists
are fixed.
Since the integers $n_i$ are given in unary,
the expression for $gt^\nu$ has polynomially
bounded exponents and is computable in
uniform $\TC$.
Lemma~\ref{lem:relative-over-k} therefore
gives the required membership algorithm.
\qed

In particular, taking $s=1$ gives uniform
$\TC$ testing of membership in $I^nM$.
Given an additional unary bound $B$, performing
these tests in parallel for $0\leq n\leq B$
also computes the truncated $I$-adic order
\[
\max\Set{n\in\{0,\ldots,B\}}{g\in I^nM}
\]
in uniform $\TC$.

\subsection{Proof of Corollary~\ref{cor:integral-dependence}}

Suppose first that $R$ is reduced.
Let $C$ denote the integral closure of $S$ in $R$.

Since $k$ is either $\Z$ or a field, every affine
$k$-algebra is a Nagata ring
\cite[Proposition~10.162.16]{Stacks}.
In particular, $S$ is Nagata.
Moreover, $R$ is an affine $S$-algebra.
It follows from
\cite[Lemma~10.162.2]{Stacks}
that $C$ is a finitely generated $S$-module.

Consequently, $C$ is an affine $k$-subalgebra
of $R$, and
\[
f\text{ is integral over }S
\quad\Longleftrightarrow\quad
f\in C.
\]
Since $C$ is fixed, the assertion follows
from Corollary~\ref{cor:subalgebra}.

For general $R$, put
\[
R_{\mathrm{red}}=R/\sqrt{0},
\]
and let $\overline S$ and $\overline f$ denote
the images of $S$ and $f$ in $R_{\mathrm{red}}$.
We claim that
\[
f\text{ is integral over }S
\quad\Longleftrightarrow\quad
\overline f\text{ is integral over }\overline S.
\]

The forward implication follows by passing
an integral dependence equation to the quotient.
Conversely, suppose that $\overline f$ satisfies
a monic polynomial over $\overline S$.
Lifting its coefficients to $S$, we obtain
a monic polynomial $P(X)\in S[X]$ such that
\[
P(f)\in\sqrt{0}.
\]
Hence $P(f)^d=0$ for some $d\geq1$, so $f$
satisfies the monic polynomial $P(X)^d$
over $S$.

This proves the claimed equivalence.
The algebra $R_{\mathrm{red}}$ and its
subalgebra $\overline S$ are fixed, and
the input expression for $\overline f$
is obtained simply by replacing the
generators of $R$ by their images.
Thus the general case reduces to the
reduced case without changing the
encoding bounds.
\qed

\subsection{Proof of Corollary~\ref{cor:integral-closures}}

Consider the Rees algebra
\[
S=R[It]=\bigoplus_{j\geq0}I^jt^j
\subseteq R[t].
\]
We use the equivalence
\begin{equation}\label{eq:integral-rees}
g\in\overline{I^n}
\quad\Longleftrightarrow\quad
gt^n\text{ is integral over }S.
\end{equation}

Indeed, if $g\in\overline{I^n}$, then $g$
satisfies an equation
\[
g^d+c_1g^{d-1}+\cdots+c_d=0,
\qquad c_j\in I^{nj}.
\]
Multiplying by $t^{nd}$ gives
\[
(gt^n)^d+
(c_1t^n)(gt^n)^{d-1}
+\cdots+c_dt^{nd}=0.
\]
Since $c_jt^{nj}\in S$, this is an integral
dependence equation for $gt^n$ over $S$.

Conversely, suppose that
\[
(gt^n)^d+a_1(gt^n)^{d-1}
+\cdots+a_d=0,
\qquad a_j\in S.
\]
Write
\[
a_j=\sum_{\ell\geq0}c_{j,\ell}t^\ell,
\qquad c_{j,\ell}\in I^\ell.
\]
Comparing coefficients of $t^{nd}$ gives
\[
g^d+c_{1,n}g^{d-1}
+\cdots+c_{d,nd}=0.
\]
Since $c_{j,nj}\in I^{nj}$, this shows that
$g\in\overline{I^n}$ and proves
\eqref{eq:integral-rees}.

The algebras $S$ and $R[t]$ are fixed affine
$k$-algebras.
Since $n$ is given in unary, the expression
for $gt^n$ satisfies the required encoding
bounds and is computable in uniform $\TC$.
The assertion now follows from
Corollary~\ref{cor:integral-dependence}.
\qed

\subsection{Proof of Corollary~\ref{cor:restricted-linear}}

Let $h_1,\ldots,h_q\in R^m$ be the columns
of the fixed matrix $H$ and put
\[
A=R^m,\qquad
K=\sum_{j=1}^q Sh_j.
\]
Then $A$ is a finitely generated $R$-module
and $K$ is a finitely generated $S$-submodule.

For an input vector $b\in R^m$, we have
\[
\exists x\in S^q\colon Hx=b
\quad\Longleftrightarrow\quad
b\in K.
\]
The assertion follows immediately from
Lemma~\ref{lem:relative-over-k}.
\qed

\section{The free metabelian case}
\label{sec:free}

For free metabelian groups, the relative membership
problem admits a simpler solution.
The group ring decomposes as a direct sum of
modules indexed by the cosets of $L$, and a fixed
finitely generated $S$-submodule is contained in
a finite subsum.
This gives a direct reduction of subgroup membership
to the word problem, without the general relative
membership theorem.

\begin{proposition}\label{prop:free}
For every fixed finitely generated subgroup
$H\leq M_r$, the subgroup membership problem
$\GWP(M_r,H)$ admits a \DLOGTIME-uniform $\TC$
many-one reduction to the word problem of a
fixed finitely generated metabelian group.
The reduction produces words of length $O(n^2)$,
where $n$ is the input word length.
\end{proposition}

\begin{proof}
Put $L=\pi(H)$, $S=\Z[L]$, and
$K=H\cap M_r'\subseteq R^r$, where $R=\Z[\Z^r]$.
By Lemma~\ref{le:kernelrelative}, the module $K$
is finitely generated over $S$.

As an $S$-module, $R$ is free, with basis
$\{t^{c_\omega}:\omega\in\Z^r/L\}$, where
$c_\omega$ is a representative of the coset
$\omega$.
Indeed, every exponent in $\Z^r$ belongs to
a unique coset of $L$, and multiplication by
elements of $S$ preserves the corresponding
summands.

Let $\Omega$ be the finite set of cosets meeting
the supports of the fixed generators of $K$.
Then
\[
C=\bigoplus_{\omega\in\Omega}\bigoplus_{j=1}^r
St^{c_\omega}e_j\cong S^q
\]
is a fixed finite-rank free $S$-module containing $K$.

Apply Proposition~\ref{prop:generalreduction}
with $G=M_r$ and $N=0$.
Unless the lattice membership test fails, it
produces a vector $f_w$ consisting of $O(n)$
signed monomials with exponent magnitudes $O(n)$,
such that
\[
\overline w\in H
\quad\Longleftrightarrow\quad
f_w\in K.
\]

Using fixed Smith normal form data for $L$,
determine which input monomials have exponent
vectors belonging to the selected cosets.
For monomials outside these cosets, test that
the sum of signs at each exponent and basis
coordinate is zero.
Since distinct monomials are linearly independent
over $\Z$, this is equivalent to $f_w\in C$.
The tests are performed in uniform $\TC$ by
computing the coset membership conditions and
the corresponding coefficient sums in parallel.
If any test fails, reject.
Otherwise, discard the monomials outside the
selected cosets, whose total contribution is zero.

Fix a basis $\ell_1,\ldots,\ell_d$ of $L$.
Using the same Smith normal form data, express
each remaining exponent uniquely as
\[
c_\omega+\sum_{i=1}^d\alpha_i\ell_i,
\qquad \omega\in\Omega.
\]
Since the basis and the coset representatives
are fixed, the coordinates $\alpha_i$ have
magnitude $O(n)$ and are computable in
uniform $\TC$.

Writing $y_i=t^{\ell_i}$ and enumerating the
displayed basis of $C$ as
$\beta_1,\ldots,\beta_q$, we thus obtain
an expression for $f_w$ as a sum of $O(n)$ terms
of the form
\[
\varepsilon y^\alpha\beta_j,
\qquad
\varepsilon\in\{1,-1\},
\qquad
y^\alpha=y_1^{\alpha_1}\cdots y_d^{\alpha_d},
\]
with exponent magnitudes $O(n)$.

Consider the fixed finitely generated metabelian
group
\[
\Gamma=(C/K)\rtimes L,
\]
with the natural left action of $L$.
Let $b_1,\ldots,b_q$ be the images of
$\beta_1,\ldots,\beta_q$ in $C/K$, and let
$s_1,\ldots,s_d$ denote the corresponding
basis elements of $L$ in $\Gamma$.
These elements generate $\Gamma$.

Under the left-action convention of
Section~\ref{sec:encoding}, the image of a term
$\varepsilon y^\alpha\beta_j$ in $C/K$
is represented in $\Gamma$ by the word
\[
s^\alpha b_j^\varepsilon s^{-\alpha},
\qquad
s^\alpha=s_1^{\alpha_1}\cdots s_d^{\alpha_d}.
\]
Each such word has length $O(n)$.
Concatenating the words corresponding to all
terms of $f_w$ gives a word of length $O(n^2)$
representing the image of $f_w$ in $C/K$.
It therefore represents the identity in $\Gamma$
if and only if $f_w\in K$.
The concatenation is constructed in uniform
$\TC$ using blocks of length $O(n)$ with
identity padding, as in
Proposition~\ref{prop:generalreduction}.

To handle rejection by either preliminary test,
take $\Gamma\times\Z$ as the target group.
If either test fails, output a fixed nontrivial
word in the additional cyclic factor.
Otherwise, regard the constructed word as a
word in $\Gamma\times\Z$.
Identity padding gives a common polynomially
bounded output length.
This yields the required \DLOGTIME-uniform
$\TC$ many-one reduction.
\end{proof}

Together with Theorem~\ref{thm:wordproblem},
Proposition~\ref{prop:free} gives a direct proof
of Theorem~\ref{thm:main} for free metabelian groups.

For general metabelian quotients, however,
the additional $R$-submodule $N$ in
\eqref{eq:exactrelative} may introduce relations
between infinitely many $L$-coset summands.
The finite-support argument above therefore
does not extend directly to arbitrary metabelian
groups, explaining the need for the integral
relative membership theorem.

\subsection*{Acknowledgments}
The authors used ChatGPT to assist with preliminary brainstorming, reviewing mathematical arguments, and refining the exposition. All mathematical arguments were developed and independently verified by the authors, who take full responsibility for the contents of the manuscript.

\bibliographystyle{amsplain}
\bibliography{bibliography}

\end{document}